\documentclass[11pt]{amsart}
\ifdefined\pdftrailerid\pdftrailerid{}\fi
\usepackage[T1]{fontenc}
\usepackage{lmodern}
\usepackage[margin=1.05in]{geometry}
\usepackage{amsmath,amssymb,amsthm,mathtools}
\usepackage{microtype}
\usepackage{tikz}
\usepackage[hidelinks]{hyperref}
\usepackage{dsfont}
\usepackage{float}
\usepackage{changes}
\usepackage[
backend=biber,
style=alphabetic,
sorting=ynt,
sortcites=true
]{biblatex}
\usepackage{tikz}
\usetikzlibrary{arrows.meta,calc,decorations.pathreplacing}

\hypersetup{pdftitle={Failure of Log-Concavity of Dirichlet Ground States on $\mathbb{CP}^n$},pdfauthor={Jia-Lin Hsu}}
\numberwithin{equation}{section}
\newtheorem{theorem}{Theorem}[section]
\newtheorem{proposition}[theorem]{Proposition}
\newtheorem{lemma}[theorem]{Lemma}
\newtheorem{corollary}[theorem]{Corollary}
\theoremstyle{remark}

\title{Failure of Log-Concavity of Dirichlet Ground States on $\mathbb{CP}^n$}
\author{Jia-Lin Hsu}
\address{Department of Mathematics \\ University of California, Santa Barbara \\  CA93106, USA}
\email{jia-lin@ucsb.edu}
\date{\today}
\begin{document}
\GenRefcontextData{sorting=ynt}
\maketitle
\begin{abstract}
We show that every locally symmetric manifold with
nonnegative and nonconstant sectional curvature admits
strictly convex domains on which the first Dirichlet
eigenfunction fails to be quasiconcave, in particular, not log-concave.
We further establish that, in dimensions $n\geq 3$,
the quasiconcavity of first Dirichlet eigenfunctions
on strictly convex domains is unstable under smooth
perturbations of the round metric on $\mathbb{S}^n$.
Our construction also yields counterexamples to
quasiconcavity for Dirichlet Schr\"odinger ground states
with convex potentials on strictly convex domains
in the round sphere.
\end{abstract}
\section{Introduction}

Let $(M^n,g)$ be a Riemannian manifold, $\Omega\Subset M$
a relatively compact smooth domain, and
$V\in C^\infty(\overline{\Omega})$ a potential function.
We consider the Dirichlet eigenvalue problem
\[
    \begin{cases}
        -\Delta_g u+Vu=\lambda u & \text{in } \Omega,\\
        u=0 & \text{on } \partial\Omega.
    \end{cases}
\]
The positive first Dirichlet eigenfunction $u_1$, which is
unique up to multiplication by a positive constant, is
referred to as the ground state of the Schr\"odinger
operator $-\Delta_g+V$ on $\Omega$.

A fundamental question in mathematical physics is how geometric and potential confinement shape ground states.
In Euclidean space, Brascamp--Lieb~\cite{MR450480}
established that the ground state $u_1$ of
Schr\"odinger operator with a convex potential on a
bounded convex domain is log-concave, i.e. $\operatorname{Hess}\log u_1\leq 0$. Singer--Wong--Yau--Yau~\cite{MR829055} gave an alternative proof and used it
to obtain a diameter-dependent lower bound for the fundamental gap $\lambda_2-\lambda_1$, which measures the minimum excitation energy
in quantum mechanics and governs the rate of
convergence of the normalized heat flow to the
ground state.
Andrews--Clutterbuck~\cite{MR2784332} subsequently
established a sharp modulus of log-concavity for
ground states and thereby resolved the fundamental
gap conjecture.

Ground-state log-concavity and fundamental gap
estimates have also been studied extensively
on Riemannian manifolds. On the round sphere, Lee--Wang~\cite{MR909159} extended the results of
Singer--Wong--Yau--Yau~\cite{MR829055} for the Dirichlet Laplacian
to convex domains. Subsequently, Dai--He--Seto--Wang--Wei--Zhang (in various subsets) established sharp fundamental gap estimates to convex domains in spheres~\cite{MR3960269,MR4124117,MR4349140}.
In contrast, Shih~\cite{MR1003017} showed that
log-concavity may fail on convex domains in
hyperbolic space, and Bourni--Clutterbuck--Nguyen--Stancu--Wei--Wheeler~\cite{MR4386445}
showed that the fundamental gap of convex domains in hyperbolic space can be arbitrarily small for any fixed diameter, which implies $\operatorname{Hess}\log u$ can not have any uniform upper 
bound. Khan--Nguyen~\cite{MR4809362} further
showed that if the manifold has negative sectional curvature at
some tangent 2-plane, then there exist convex domains whose ground states
fail to be log-concave.
For further results on concavity properties and
related spectral problems on Riemannian manifolds,
we refer to~\cite{MR4809362,MR4498169,MR4911814,MR5071757,MR5143892,dai2026logconcavitylevelsethoroconvexityeigenfunction,dai2026largediameterfundamentalgaplowerbound,zhang2026logconcavitylevelsetcurvature,MR4502392,MR4937350,MR1799430}.

A natural next step is to study locally symmetric
manifolds of positive sectional curvature.
Lu conjectured that the Dirichlet
ground state of every convex domain in $\mathbb{CP}^n$
is log-concave, as recorded in
Dai--Seto--Wei~\cite[p.7]{DaiSetoWei2019}.
Partial affirmative answers to this conjecture
have recently been obtained by
Xia~\cite{xia2026logconcavitydirichleteigenfunctionsmathbbcp2}
and Cho~\cite{cho2026logconcavityfundamentalgapscomplex}
under stronger boundary convexity assumptions,
and by Hsu~\cite{hsu2026strictlogconcavitydirichleteigenfunctions}
with the sharp boundary convexity threshold under $U(1)\times U(n-1)$-symmetry for $n=2,3,4$.
Although Aryan--Law~\cite{MR4931465}
established concavity principles for elliptic and
parabolic equations on locally symmetric manifolds
of non-negative sectional curvature, it does not
give the log-concavity of Dirichlet ground
states\cite[p.4]{MR4931465}. Here, we construct counterexamples on every locally symmetric manifold
with nonnegative and nonconstant sectional curvature.
    
\begin{theorem}\label{counterexamples on locally symmetric space}
    Let $(M^n,g)$ be a locally symmetric manifold
    whose sectional curvature is non-negative and non-constant.
    Then, for every sufficiently small $d>0$, there exists a smooth
    strictly convex domain
    $\Omega\Subset M$ with
    $\operatorname{diam}_g(\Omega)=d$
    whose first Dirichlet eigenfunction has a
    regular superlevel set with a non-geodesically-convex connected component.\footnote{Throughout this paper, a smooth domain is
called strictly convex if its boundary has positive
definite second fundamental form. For connected domains
contained in a sufficiently small convex normal
neighborhood, this is equivalent to geodesic convexity
with strictly convex boundary.}
\end{theorem}

In the case $M=S^2\times S^2$, this result provides a
negative answer to a question raised by Korevaar in
1987~\cite[p.120]{MR872895} concerning the convexity
of the level sets of $u$ 
Theorem~\ref{counterexamples on locally symmetric space} also
disproves Lu's conjecture.
Moreover, on $(\mathbb{CP}^n,g_{FS})$ with
$1\leq K_{g_{FS}}\leq 4$ and $n\geq 2$, such
counterexamples can be constructed on
$U(n-1)$-invariant domains of any prescribed
diameter $0<d<\frac{\pi}{2}$.
Thus, the $U(1)\times U(n-1)$-symmetry assumption
in the log-concavity result of
Hsu~\cite{hsu2026strictlogconcavitydirichleteigenfunctions}
cannot be weakened to $U(n-1)$-symmetry alone.

In fact, our construction 
is more general. It
applies to a Riemannian manifold $(M^n,g)$ with an totally geodesic submanifold $B^k$ with a curvature anisotropy condition. See Theorem~\ref{Failure of Log-Concavity with curvature anisotropy}.  
In particular, our construction applies to Riemannian products
$(S^n\times M, g_{S^n}\oplus g)$ for $n\geq 2$. 

Another natural question is whether the log-concavity
of Dirichlet ground states on the round sphere is
stable under perturbations of the ambient metric. In dimension two, quantitative stability results
for log-concavity were established by
Khan--Nguyen--Tuerkoen--Wei~\cite{MR4870313}
and Khan--Tuerkoen--Wei~
\cite{khan2023modulusconcavityfundamentalgap}. In higher dimensions, however, we show that
even quasiconcavity is unstable under smooth
perturbations of the round metric.
\begin{theorem}\label{Cinfty instability of log-concavity}
    For every integer $n\geq 3$, there exists a family of smooth metrics $\{g_{\delta}\}_{0<\delta<1}$ on $\mathbb S^n$ such that $g_{\delta}\to g_{\mathbb{S}^n}$ smoothly as $\delta\to 0$, and
    for every $0<\delta<1$ and $0<d<\pi$,
    there exists a smooth strictly 
    convex domain $\Omega\subset(\mathbb S^n,g_\delta)$
    with $\operatorname{diam}_{g_\delta}(\Omega)=d$
    whose first Dirichlet eigenfunction has a
    regular superlevel set with a non-geodesically-convex connected component.
\end{theorem}

We next show that the log-concavity theorem of Brascamp--Lieb~\cite{MR450480}
does not extend to Schr\"odinger operators with convex potential on the round sphere,
even with log-concavity replaced by quasiconcavity.

\begin{theorem}\label{counterexamples for Schrodinger operators}
    For every integer $n\geq 2$ and $0<d<\pi$, there exists a strictly convex domain $\Omega$ in $\mathbb{S}^n$ and a convex potential function $V$ defined on $\overline{\Omega}$ such that $\operatorname{diam}(\Omega)=d$ and the first Dirichlet eigenfunction to the Schr\"odinger operator $-\Delta+V$ on $\Omega$ has a regular superlevel set with a non-geodesically-convex component.

\textbf{Remark.} This complements the positive result of
Cho--Wei--Yang~\cite{MR4840306}, who established a modulus
of concavity under an additional spectral condition. Log-concavity in this setting was asserted by
Ling~\cite[p.261 Remark 1]{MR1226831} without proof, referring to the continuity method. See Cho--Wei--Yang~\cite{MR4840306} for a discussion
of the additional difficulties arising from curvature.
\end{theorem}

These theorems share a common proof framework, which is organized in this note in the following way.
As in the constructions of
Bourni--Clutterbuck--Nguyen--Stancu--Wei--Wheeler~
\cite{MR4386445}, we consider a sequence
of smooth strictly convex thin-tube-like domains $\Omega_i$ along
a totally geodesic submanifold $B$, collapsing to
a strictly convex domain $D$ in $B$.
In Section~\ref{Fiberwise Reduction},
we estimate the error in approximating the
ground states $u_i$ by separation of variables
using the first eigenfunction in the transverse disk
(Proposition~\ref{transverse approximation}).
In particular, it transfers the geometric confinement induced by thin-tube to potential confinment, and hence we derive an approximate Schr\"odinger equation
on $B$ with potential determined by the height
functions
(Proposition~\ref{asymptotics on the base to the separation of variables}).
In Section~\ref{Agmon Asymptotics for Thin Domains},
we use this equation to establish the logarithmic
Agmon asymptotics, i.e. $-\epsilon_i\log u_i$ converges to the Agmon distance $S$ locally uniformly
(Theorem~\ref{Agmon Asymptotics}).
These asymptotics are then transferred to the
ground states of the corresponding Schr\"odinger
operators by a comparison argument
(Corollary~\ref{Schrodinger logarithmic transfer}). Our analysis of ground-state asymptotics draws on semiclassical analysis; see the beginning of Section~\ref{section: Agmon Asymptotics}
for a brief historical discussion.

We next construct strictly convex
thin domains for which the Agmon distance $S$
fails to be quasiconvex.
In Section~\ref{Construction of Convex Thin Domains},
we construct such domains with partially prescribed
height functions subject to conditions involving
the normal Jacobi operator of $B$ in $M$
(Proposition~\ref{prop:convex-thin-tubes}).
By exploiting the curvature anisotropy condition
\eqref{Jacobi operator condition}, we choose suitable
height functions so that $S$ fails to be quasiconvex
along a short geodesic segment
(Proposition~\ref{prop:nonconvex-agmon}).
Combining these results, we establish the failure
of quasiconcavity under a general curvature
anisotropy condition
(Theorem~\ref{Failure of Log-Concavity with curvature anisotropy}),
from which our main theorems follow.

\textbf{Acknowledgments.}
I am grateful to my advisor, Professor Guofang Wei, for her guidance and valuable suggestions throughout this research and the preparation of this manuscript. I would also like to thank Ruochen Xue for many stimulating discussions.
I thank Yusen Xia for discussions at an early stage of this work.
This work was partially supported by NSF Grant DMS-2403557.

\textbf{AI Usage Statement.}
The author used OpenAI's ChatGPT (GPT-6.2) to
investigate how positive curvature affects the
log-concavity of Dirichlet ground states.
The author formulated a series of conjectures
and used ChatGPT to explore these conjectures
and develop initial proofs.
As the investigation progressed, the author
refined the conjectures and shifted the focus
toward developing a unified theoretical framework
based on logarithmic Agmon asymptotics and
curvature anisotropy.
The author subsequently revised and simplified
several steps of the proofs.
The manuscript was rewritten by the author
and polished with the assistance of ChatGPT.
\section{Logarithmic Agmon Asymptotics}
\label{section: Agmon Asymptotics}
In this section, we study the asymptotic behavior of
Dirichlet ground states on thin-tube-like domains
in the following setting.
Let $(M^n,g)$ be the ambient Riemannian manifold and
$B^k\subset M$ a smooth embedded base submanifold
with a tubular neighborhood $U$ given by the
normal exponential map
\[
    \exp^\perp:
    \{(x,v)\in NB:|v|<r_0\}\longrightarrow U,
\]
which we assume to be a diffeomorphism. Let $\pi$ denote the projection to $B$. We prescribe the thickness of the domains using
a smooth height function $a:\overline{D}\to\mathbb R^+$
attaining a unique maximum at $o\in B$.
However, we prescribe the exact fiber radii only
over a portion of the base manifold.
More precisely, let $o\in G\Subset D\Subset B^k$
be nested relatively compact smooth domains.
We consider
smooth domains $\Omega_i$ contained in the tube such that
\begin{equation}\label{definition of thin-tube-like domains}
    \begin{aligned}
        \Omega_i&\subset \bigcup_{x\in D}\operatorname{exp}_{x}^{\perp}(B_{\epsilon_ia(x)}(0))\\
        \Omega_i\cap \pi^{-1}(x)&=\operatorname{exp}_{x}^{\perp}(B_{\epsilon_ia(x)}(0)) \ \text{for every }x\in G
    \end{aligned}
\end{equation}
for some $\epsilon_i\to 0$. Our main goal is to establish logarithmic asymptotics
for the $L^2$-normalized first Dirichlet eigenfunctions
$u_i$ of the Laplacian on $\Omega_i$ and then derive
analogous asymptotics for ground states of
Schr\"odinger operators on the base manifold.

The connection between these two problems can be
understood through the idea underlying the
Born--Oppenheimer approximation~\cite{born1927quantentheorie}:
under a separation of scales, one reduces the
original eigenvalue problem to a lower-dimensional
one by treating an eigenvalue of the operator in
the fast variables as an effective potential
for the slow variables. As an example, this idea is illustrated in the works of
Grieser--Jerison~\cite{MR1470858} and
Friedlander--Solomyak~\cite{MR2506330},
who related the behavior of eigenvalues and
eigenfunctions of the Dirichlet Laplacian
on thin planar domains to that of associated
one-dimensional Schr\"odinger operators.
Lampart--Teufel--Wachsmuth~\cite{MR2885171}
further established higher-order effective operator
approximations for Dirichlet Laplacian on
thin tubular domains with varying cross-sections
in Riemannian manifolds.
In our setting, the corresponding effective
potential, after subtracting its minimum, is
given by
\begin{equation}\label{definition of potential V}
    V(x):=\mu(x)-\mu(o)
    =\frac{\Lambda_{n-k}}{a(x)^2}
    -\frac{\Lambda_{n-k}}{a(o)^2},
\end{equation}
where $\Lambda_{n-k}$ denotes the first Dirichlet
eigenvalue of the unit ball in $\mathbb R^{n-k}$ and $\mu(x)$ is the first eigenvalue of transverse euclidean ball in $\mathbb{R}^{n-k}$ of radius $a(x)$.
This leads us to consider the Schr\"odinger operator
\(
    -\Delta_B+\epsilon_i^{-2}V.
\) For related work on spectral problems on
tubular domains in Riemannian manifolds and fiber bundles, see~\cite{MR4386445,MR1003017,MR1949351,MR3411741,MR3623234,MR2273964,MR2485476,MR2998145,MR3328544}.

The asymptotic behavior of ground states of
Schr\"odinger operators of the form
$-\Delta+\epsilon_i^{-2}V$ as $\epsilon_i\to 0^+$
has been extensively studied in semiclassical analysis (see \cite{MR1735654,MR960278} for background).
Its mathematical origins can be traced back to the
Liouville~\cite{Liouville1837} and Green~\cite{green1838}'s method and the subsequent work of
Jeffreys~\cite{MR1575202} on the asymptotic behavior
of solutions to $\epsilon^2 u'' + Q(x)u = 0$
as $\epsilon\to 0^+$. Wentzel~\cite{wentzel1926verallgemeinerung},
Kramers~\cite{kramers1926wellenmechanik}, and
Brillouin~\cite{brillouin1926mecanique} later established
related asymptotic methods for Schr\"odinger operators
in quantum mechanics, now collectively known as the
WKB method, which formally predicts that the limiting
logarithmic profile $S$ of ground states $-\epsilon_i\log u_i$ satisfies an
eikonal equation:
\begin{equation}
    |\nabla S|^2=V-\min V.
\end{equation}
In Euclidean space, under suitable assumptions
on the potential $V$, Simon~\cite[Theorem 2.3]{MR750717}
established logarithmic asymptotics for ground states of Schr\"odinger operators $-\Delta+\epsilon^{-2}V$
in terms of the Agmon distance to the potential wells. In our single-well setting, the Agmon distance is defined by
\begin{equation}\label{definition of Agmon distance}
    S(x)=d_V^D(o,x):=\inf_{\gamma}L_V(\gamma),
    \qquad
    L_V(\gamma):=\int_0^1
    \sqrt{V(\gamma(t))}|\dot{\gamma}(t)|_g\,dt,
\end{equation}
where the infimum is taken over all smooth curves
$\gamma:[0,1]\to D$ joining $o$ to $x$. In the Riemannian setting, Helffer--Sj\"ostrand\cite[eq. 2.1]{MR811650} obtained
exponential upper bounds for eigenfunctions. In our setting for thin-tube-like domains in Riemannian manifolds, we prove the logarithmic Agmon asymptotic on $G$ as long as $d_V^D(o,x)=d_V^G(o,x)$ for every $x\in G$.

The remaining part of section is organized as follows. In Section~\ref{Fiberwise Reduction}, we first use approximate separation of variables to derive an effective Schrödinger equation on the base, with quantitative error estimates (Proposition~\ref{asymptotics on the base to the separation of variables}). We then prove the logarithmic Agmon asymptotics for first Dirichlet eigenfunctions on thin domains (Theorem~\ref{Agmon Asymptotics}) in Section~\ref{Agmon Asymptotics for Thin Domains}, where we also establish the corresponding asymptotics for the associated Schrödinger operator.

\subsection{Approximate Separation of Variables and Effective Equation}
\label{Fiberwise Reduction}
We first establish a fiberwise Poincar\'e inequality, which bounds the effective potential energy by the total kinetic energy up to a small geometric error. As in the argument of Krej\v{c}i\v{r}\'ik~\cite[Proof of Theorem 1]{MR1949351}, the idea is to estimate the Rayleigh quotient in transverse direction and the geometric distortion of normal exponential map.

\begin{lemma}
\label{fiberwise Poincare}
    Let $\Omega_i$ be thin-tube-like domains defined in~\eqref{definition of thin-tube-like domains}. Then for every
    $v\in W^{1,2}_{0}(\Omega_i)$ and sufficiently largr $i$,
    \[
        \epsilon_i^2
        \int_{\Omega_i}|\nabla v|^2
        \geq
        \int_{\Omega_i}
        (\mu\circ\pi-C\epsilon_i)v^2,
    \]
    where $C>0$ is a constant depending only on $(M^n,g)$,  $D$, and the height function $a$.
\begin{proof}
We first consider functions $v\in C_c^\infty(\Omega_i)$. Set
$w(x,z)=v(\exp_x^\perp z)$ and extend it by zero
to the tube over $D$.
By smoothness of the normal exponential map
and compactness of $\overline D$, we have
\[
    |\nabla v|^2\circ\exp^\perp
    \geq (1-C\epsilon_i)|\nabla_z w|^2, \qquad (1-C\epsilon_i)\,dz\,d\operatorname{vol}_B
    \leq (\exp^\perp)^*d\operatorname{vol}_g
    \leq (1+C\epsilon_i)\,dz\,d\operatorname{vol}_B.
\]
for sufficiently large $i$ and some constant
$C>0$ depending only on $(M,g),D$ and $a$. Applying the Dirichlet Poincar\'e inequality
on each normal fiber, we obtain
\[
\begin{aligned}
    \epsilon_i^2\int_{\Omega_i}|\nabla v|^2
    \,d\operatorname{vol}_g
    &\geq (1-C\epsilon_i)^2\epsilon_i^2
    \int_D\int_{B_{\epsilon_i a(x)}(0)}
    |\nabla_z w|^2\,dz\,d\operatorname{vol}_B\\
    &\geq (1-C\epsilon_i)^2
    \int_D\int_{B_{\epsilon_i a(x)}(0)}
    \mu(x)w^2\,dz\,d\operatorname{vol}_B\\
    &\geq \frac{(1-C\epsilon_i)^2}{1+C\epsilon_i}
    \int_{\Omega_i}(\mu\circ\pi)v^2
    \,d\operatorname{vol}_g\\
    &\geq
    \int_{\Omega_i}
    (\mu\circ\pi-C'\epsilon_i)v^2
    \,d\operatorname{vol}_g,
\end{aligned}
\]
where the last inequality follows from
$(1-C\epsilon_i)^2/(1+C\epsilon_i)
\geq 1-3C\epsilon_i$ and the boundedness of
$\mu$ on $\overline D$.
Therefore, this lemma follows by density of
$C_c^\infty(\Omega_i)$ in $W_0^{1,2}(\Omega_i)$.
\end{proof}\end{lemma}

Since the energy in transverse direction dominates as the tube becomes thinner,
the ground-states concentrate on the single well $o$, and
the energy converge to the lowest potential $\mu(o)$ after rescaling.
We prove them by considering test functions constructed from the transverse ground states
as in the work of Lampart--Teufel--Wachsmuth~\cite[p.184,185]{MR2885171} on spectral asymptotics for thin tubular domains.
\begin{lemma}\label{eigenvalue estimate}
    Let $\Omega_i$ be thin-tube-like domains defined in~\eqref{definition of thin-tube-like domains}, $G'\Subset G$ a relatively compact domain containing $o$. Then 
    there exists a constant $C=C(M,g,D,G',a)>0$ such that 
    \[
    \left|
\epsilon_i^2\lambda_1(\Omega_i)-\mu(o)
        \right|\leq C\epsilon_i,\qquad
        \int_{\Omega_i\cap\pi^{-1}(G')}u_i^2
\geq 1-C\epsilon_i
    \]
    for sufficiently large $i$.
\begin{proof}
We first prove that $\mu(o)-C\epsilon_i\leq \epsilon_i^2\lambda_1(\Omega_i)\leq \mu(o)+C\epsilon_i$ for sufficiently large $i$ and such constant $C=C(M,g,D,a)$. Notice that the lower bound for $\epsilon_i^2\lambda_1(\Omega_i)$ follows directly from
Lemma~\ref{fiberwise Poincare}, since
$\mu\geq\mu(o)$ on $D$.

On the other hand, to derive the desired upper bound for $\epsilon_i^2\lambda_1(\Omega_i)$, we construct test functions in the spirit of separation of variables. Let $i$ be a sufficiently large integer, $G_0\Subset G$ be a relatively compact neighborhood of $o$ so that
$NB$ admits an trivialization over $G_0$. Given a nonzero $\chi\in C_c^\infty(G_0)$, define
\(
    v(\exp_x^\perp(\epsilon_i y))
    :=\chi(x)\varphi_x(y)
\)
on the fibers over $G_0$ and extend it by zero elsewhere, where $\varphi_{x}:B_{a(x)}(0)\to \mathbb{R}^+$ is the $L^2$-normalized first Dirichlet eigenfunction on euclidean ball $B_{a(x)}(0)\subset \mathbb{R}^{n-k}$. Since $\varphi_{x}$ satisfies the Dirichlet condition and $\operatorname{supp}(\chi)\subset G_0$, we have $v\in W^{1,2}_0(\Omega_i)$.

We next estimate the Rayleigh quotient for an arbitrary
choice of $\chi$. Since $a$ is smooth and positive on $\overline{D}$,
the scaling properties of the transverse ground states give
$|\varphi_x(y)|+|\nabla_x\varphi_x(y)|\leq C$
for all $x\in G_0$ and $y\in B_{a(x)}$,
where $C>0$ depends only on $(M,g)$, $D$, and $a$. Moreover, by considering the product metric on the trivialization of $NG_0$, since the metric coincides along $G_0$, we obtain\[
\begin{aligned}
\epsilon_i^2\lambda_1(\Omega_i)
&\leq
\epsilon_i^2
\frac{\int_{\Omega_i}|\nabla v|^2}
     {\int_{\Omega_i}v^2}\\
&\leq
\frac{
(1+C\epsilon_i)\epsilon_i^{n-k}
\int_{G_0}\int_{B_{a(x)}}
\left(
\chi^2|\nabla_y\varphi_x|^2
+\epsilon_i^2|\nabla_x(\chi\varphi_x)|^2
\right)dy\,d\mathrm{vol}_B
}{
(1-C\epsilon_i)\epsilon_i^{n-k}
\int_{G_0}\int_{B_{a(x)}}
\chi^2\varphi_x^2\,dy\,d\mathrm{vol}_B
}\\
&\leq
(1+C'\epsilon_i)
\frac{
\int_{G_0}
\left[
\mu\chi^2+C\epsilon_i^2
\left(|\nabla\chi|^2+\chi^2\right)
\right]d\mathrm{vol}_B
}{
\int_{G_0}\chi^2\,d\mathrm{vol}_B
}\\
&\leq
\frac{\int_{G_0}\mu\chi^2\,d\mathrm{vol}_B}
     {\int_{G_0}\chi^2\,d\mathrm{vol}_B}
+C''\epsilon_i
+C''\epsilon_i^2
\frac{\int_{G_0}|\nabla\chi|^2\,d\mathrm{vol}_B}
     {\int_{G_0}\chi^2\,d\mathrm{vol}_B},
\end{aligned}
\]
where we used the normalization of $\varphi_x$,
the uniform bound on its longitudinal derivatives,
and the inequality
$(1+C\epsilon_i)/(1-C\epsilon_i)\leq 1+C'\epsilon_i$
for sufficiently large $i$.
for sufficiently large $i$, where $C,C',C''>0$ are some constants depending only on $(M,g),D$.

Now, we choose $\chi$ to concentrate near the minimizer $o$ of $\mu$.
Fix a nonzero $\eta\in C_c^\infty(T_oB)$ and set
$\chi(x)=\eta(\exp_o^{-1}(x)/\sqrt{\epsilon_i})$,
extended by zero outside the normal coordinate neighborhood
of $o$. For sufficiently large $i$, its support is contained
in $G_0$. Since $\mu$ is smooth and attains its minimum at $o$,
we have
$\sup_{\operatorname{supp}\chi}\mu\leq\mu(o)+C\epsilon_i$ for some constant $C>0$ depending only on $(M,g),D,$ and $a$.
Moreover, by scaling,
\[
    \frac{\int_{G_0}|\nabla\chi|^2\,d\mathrm{vol}_B}
         {\int_{G_0}\chi^2\,d\mathrm{vol}_B}
    \leq C\epsilon_i^{-1}
\]
for some constant depending on $(M,g)$ and $D$.
Substituting these estimates into the Rayleigh quotient
estimate yields
$\epsilon_i^2\lambda_1(\Omega_i)\leq\mu(o)+C\epsilon_i$,
which completes the proof of the first statement.

Finally, we establish the concentration of the ground states.
By Lemma~\ref{fiberwise Poincare} and the normalization
of $u_i$, we have
\[
\epsilon_i^2\lambda_1(\Omega_i)
=\epsilon_i^2\int_{\Omega_i}|\nabla u_i|^2\geq (1-C\epsilon_i)
\int_{\Omega_i}(\mu\circ\pi)u_i^2\geq \mu(o)+\int_{\Omega_i}(V\circ\pi)u_i^2
-C'\epsilon_i,
\]
where we used the uniform boundedness of $\mu$ on $D$. Combining this with the first statement yields
$\int_{\Omega_i}(V\circ\pi)u_i^2\leq C\epsilon_i$. Moreover, since $o$ is the unique minimum of $\mu$,
we have $c_{G'}:=\inf_{\overline{D}\setminus G'}V>0$.
Consequently,
\[
c_{G'}\left(1-\int_{\Omega_i\cap\pi^{-1}(G')}u_i^2\right)
=c_{G'}\int_{\Omega_i\setminus\pi^{-1}(G')}u_i^2\leq\int_{\Omega_i\setminus\pi^{-1}(G')}
(V\circ\pi)u_i^2\leq\int_{\Omega_i}(V\circ\pi)u_i^2
\leq C\epsilon_i,
\]
which gives the desired concentration estimate.
\end{proof}
\end{lemma}

Now, we approximate the ground-states $u_i$ on thin-tube-like domains $\Omega_i$ by its projection onto the transverse ground-states. More precisely, we define
\begin{equation}\label{definition of bi}
    b_i(x):=\int_{B_{a(x)}(0)}
    u_i(\exp_x^\perp(\epsilon_i y))
    \varphi_x(y)\,dy.
\end{equation}
and use the fundamental gap in transverse direction to control the $L^2$ approximation error\footnote{Since $\varphi_x$ is radial, $b_i$ is independent
of the choice of orthonormal trivialization
of the normal bundle.}; see also Friedlander--Solomyak~\cite[eqs.~(3.2)--(3.5)]{MR2506330} for a similar estimate on narrow strips. Moreover, using the Harnack inequality and boundary estimates, we  establish a pointwise comparison between $b_i$ and the restriction of $u_i$ along $B$, similar to Grieser--Jerison~\cite[Lemma 3.2]{MR1470858}'s work on planar domains.

\begin{proposition}[Approximate Separation of Variables]
\label{transverse approximation}
Let $\Omega_i$ be thin-tube-like domains defined in~\eqref{definition of thin-tube-like domains}, $b_i$ the projection of ground-states defined in ~\eqref{definition of bi}.
\begin{enumerate}
    \item[(i)] 
Then there exists a constant $C>0$, depending only on $(M,g),D,G$ and $a$, such that
\[
    \int_G\int_{B_{\epsilon_i a(x)}(0)}
    \left|
        u_i(\exp_x^\perp(v))
        -b_i(x)\varphi_x(v/\epsilon_i)
    \right|^2
    \,dv\,d\mathrm{vol}_B
    \leq C\epsilon_i.
\]
for sufficiently large $i$.
    \item[(ii)] Moreover, for every relatively compact
$G'\Subset G$, there exist constants $c,C>0$, depending on $(M,g),D,G',$ and $a$,
such that
\[
    cu_i(x)\leq b_i(x)\leq Cu_i(x)
\]
for every $x\in G'$ and sufficiently large $i$.
\end{enumerate}
\begin{proof}
\begin{enumerate}
\item[(i)]
For convenience, write
$w_i(x,v)=u_i(\exp_x^\perp(v))$ and
$r_i(x,v)=w_i(x,v)-b_i(x)\varphi_x(v/\epsilon_i)$.
We denote by $T_i$ the normal disk bundle
of radius $\epsilon_i a(x)$ over $G$,
equipped with the measure
$dv\,d\mathrm{vol}_B$.

Since the height function $a$ is smooth and positive on $\overline D$,
the transverse fundamental gap has a uniform positive lower bound
\[
    \gamma:=\inf_{x\in\overline D}
    \left(\lambda_2(B_{a(x)}(0))-\mu(x)\right)>0.
\]
By construction, the remainder term $r_i(x,\cdot)$ is orthogonal to
the first Dirichlet eigenfunction on the euclidean ball
$B_{\epsilon_i a(x)}(0)$,
and hence we obtain
\[
\gamma\|r_i\|_{L^2(T_i)}^2
    \leq
    \epsilon_i^2\|\nabla_v w_i\|_{L^2(T_i)}^2
    -\mu(o)\|w_i\|_{L^2(T_i)}^2.
\]
by applying the spectral gap inequality on each
normal fiber and using $\mu\geq\mu(o)$.
By Lemma~\ref{eigenvalue estimate} and the first order Taylor expansion of metric and volume as in the proof of that Lemma, we have
\(
    \|w_i\|_{L^2(T_i)}^2=1+O(\epsilon_i)
\)
and
\[
    \epsilon_i^2\|\nabla_v w_i\|_{L^2(T_i)}^2
    \leq (1+C\epsilon_i)\epsilon_i^2
    \lambda_1(\Omega_i)
    \leq\mu(o)+C'\epsilon_i.
\]
for some constants depending only on $(M,g),D,G,$ and $a$.
Combining these estimates yields
$\|r_i\|_{L^2(T_i)}^2\leq C\epsilon_i$,
as desired.

\item[(ii)]
The second assertion follows from standard elliptic estimates.
Fix $G'\Subset G$. In local normal bundle
coordinates centered at $x\in G'$, rescaling
all coordinates by $\epsilon_i$ yields domains
locally $C^2$-close to the Euclidean cylinders
$\mathbb R^k\times B_{a(x)}(0)$, with metrics
converging in $C^2$ to the Euclidean metric,
uniformly in $x\in G'$.
Moreover, by Lemma~\ref{eigenvalue estimate},
the rescaled eigenvalues
$\epsilon_i^2\lambda_1(\Omega_i)$ are uniformly bounded.
Thus, the interior Harnack inequality and the
boundary Carleson estimate give
\[
    \sup_{|y|<a(x)}
    u_i(\exp_x^\perp(\epsilon_i y))
    \leq Cu_i(x),\qquad \inf_{|y|\leq a(x)/2}
u_i(\exp_x^\perp(\epsilon_i y))
    \geq cu_i(x),
\]
for sufficiently large $i$ and some constant $C,c>0$ depending only on $(M,g),D,G$ and $a$.
Since $\varphi_x$ is positive and its integrals
over $B_{a(x)}(0)$ and $B_{a(x)/2}(0)$
are uniformly bounded from above and away
from zero, integrating against $\varphi_x$
yields
\[
    cu_i(x)\leq b_i(x)\leq Cu_i(x),
\]
by choosing another constants if necessary.
\end{enumerate}
\end{proof}
\end{proposition}

We now derive an effective Schr\"odinger equation for $b_i$ by projecting the eigenfunction equation onto the transverse ground states, as in Grieser--Jerison~\cite[p.~54]{MR1470858}. The error terms are controlled by standard elliptic estimates.
\begin{proposition}[Effective Schr\"odinger Equation]
\label{asymptotics on the base to the separation of variables}
Let $\Omega_i$ be thin-tube-like domains defined in~\eqref{definition of thin-tube-like domains}, $b_i$ the projection of ground-states defined in ~\eqref{definition of bi}, $V$ the potential function defined in~\eqref{definition of potential V}. Then for every relatively compact $G'\Subset G$,
there exists a constant $C>0$ depending only on $(M,g),D,G'$ and $a$, such that
\begin{enumerate}
    \item[(i)]
    $|\nabla_B\log b_i|\leq C/\epsilon_i$;
    \item[(ii)]
    $|-\epsilon_i^2\Delta_B b_i+Vb_i|
    \leq C\epsilon_i b_i$
\end{enumerate}
on $G'$ for all sufficiently large $i$.
\begin{proof}
Fix $G'\Subset G$. As in the proof of
Proposition~\ref{transverse approximation}, write
$w_i(x,v)=u_i(\exp_x^\perp(v))$ on the normal bundle
and let $E_i=\epsilon_i^2\lambda_1(\Omega_i)$.
By the same rescaling argument, the boundary
Carleson estimate and standard elliptic estimates
up to the lateral boundary give
\[
    |\partial_x^\alpha\partial_v^\beta w_i(x,v)|
    \leq C\epsilon_i^{-|\alpha|-|\beta|}u_i(x),
    \qquad |\alpha|+|\beta|\leq 2,
\]
in local orthonormal trivializations of the normal bundle,
for $x\in G'$ and $v\in B_{\epsilon_i a(x)}(0)$,
where $C>0$ depends only on $(M,g),D,G'$ and $a$.
Moreover, by scaling, $\varphi_x$ and its first
and second derivatives in $x$ are uniformly bounded.

\begin{enumerate}
\item[(i)]
Since both $w_i(x,\epsilon_i y)$ and $\varphi_x(y)$
vanish on $\partial B_{a(x)}(0)$, differentiating
the fiber integral gives
\[
    \partial_x b_i
    =\int_{B_{a(x)}(0)}
    \left(
        \partial_x w_i(x,\epsilon_i y)\varphi_x
        +w_i(x,\epsilon_i y)\partial_x\varphi_x
    \right)dy.
\]
By the preceding derivative estimates and
Proposition~\ref{transverse approximation},
\[
    |\nabla_B b_i|
    \leq C\epsilon_i^{-1}u_i(x)
    \leq C'\epsilon_i^{-1}b_i(x),
\]
where $C'>0$ depends only on $(M,g),D,G'$ and $a$.

\item[(ii)]
In normal
bundle, the ambient metric differs from the product
metric $g_B\oplus g_{\mathrm{Eucl}}$ by $O(|v|)$,
with uniformly bounded first derivatives.
Consequently, the second-order coefficients of
the corresponding Laplacians differ by $O(|v|)$,
while their first-order coefficients differ by $O(1)$.
Combining this observation with the preceding
derivative estimates, we obtain
\[
    -\epsilon_i^2(\Delta_v+\Delta_B)w_i
    =E_iw_i+\mathcal R_i,
    \qquad
    |\mathcal R_i(x,v)|\leq C\epsilon_i u_i(x),
\]
where $\Delta_B$ acts on the base variables
with $v$ fixed.

Since the integrand $w_i(x,\epsilon_i y)\varphi_x(y)$
and its first derivatives in $x$ vanish on
$\partial B_{a(x)}(0)$, differentiating the fiber
integral twice produces no boundary terms.
In the following computation, $w_i$, $\mathcal R_i$
and the derivatives of $w_i$ are evaluated at
$(x,\epsilon_i y)$.
Using $-\Delta_y\varphi_x=\mu(x)\varphi_x$
and integration by parts, we obtain
\[
\begin{aligned}
    &-\epsilon_i^2\Delta_B b_i+(\mu-E_i)b_i\\
    &=\int_{B_{a(x)}(0)}
    \left(-\epsilon_i^2\Delta_B(w_i\varphi_x)
    +(\mu-E_i)w_i\varphi_x\right)dy\\
    &=\int_{B_{a(x)}(0)}
    \left(-\epsilon_i^2\Delta_B(w_i\varphi_x)
    -\epsilon_i^2(\Delta_v w_i)\varphi_x
    -E_iw_i\varphi_x\right)dy\\
    &=\int_{B_{a(x)}(0)}\mathcal R_i\varphi_x\,dy
    -\epsilon_i^2\int_{B_{a(x)}(0)}
    \left(2\langle\nabla_x w_i,\nabla_x\varphi_x\rangle
    +w_i\Delta_B\varphi_x\right)dy.
\end{aligned}
\]
By the preceding derivative estimates and
Proposition~\ref{transverse approximation},
the right-hand side is bounded in absolute value
by $C\epsilon_i u_i(x)\leq C'\epsilon_i b_i(x)$.
Finally, Lemma~\ref{eigenvalue estimate} gives
$|E_i-\mu(o)|\leq C\epsilon_i$.
Since $V=\mu-\mu(o)$, we conclude that
\[
    |-\epsilon_i^2\Delta_B b_i+Vb_i|
    \leq C\epsilon_i b_i,
\]
where $C>0$ depends only on $(M,g),D,G'$ and $a$.
\end{enumerate}
\end{proof}
\end{proposition}

The preceding approximate Schr\"odinger equation,
together with the standard elliptic
mean-value inequality, gives the following
local pointwise estimate.
\begin{corollary}\label{elliptic interior estimate}
Let $\Omega_i$ be thin-tube-like domains defined in~\eqref{definition of thin-tube-like domains}, $b_i$ the projection of ground-states defined in ~\eqref{definition of bi}. Then for every relatively compact $G'\Subset G$, there exists a constant $C_{G'}>0$ depending only on $G'$ such that $b_i(x)\leq C_{G'}\epsilon_i^{-k/2}\|b_i\|_{L^2(B_{\epsilon_i}(x))}$ for all $x\in G'$ and sufficiently large $i$.
\begin{proof}
    Let $G'\subset G$ be a relatively compact open subset of $G$.
    By Proposition~\ref{asymptotics on the base to the separation of variables}-(ii), since $V\geq 0$, we have $\Delta_{B}b_i\geq -\frac{b_i}{\epsilon_i^2}$
    for all sufficiently large $i$. Therefore, by the mean-value inequality~\cite[Proposition 4.7]{MR2195407},
    \[
        b_i(x)^2\leq C\epsilon_i^{-k}\int_{B_{\epsilon_i}^{B}(x)}b_i^2d\operatorname{vol}_{B}(y),
    \]
    for some constant $C_{G'}$ depending only on $G'$, and hence $b_i(x)\leq C_{G'}\epsilon_i^{-k/2}||b_i||_{L^2(B_{\epsilon_i}(x))}$.
\end{proof}
\end{corollary}

\subsection{Agmon Asymptotics for Thin Domains}
\label{Agmon Asymptotics for Thin Domains}

We now use the effective equation to establish
the Agmon asymptotics. By the preceding gradient
estimate, the functions
$f_i:=-\epsilon_i\log b_i$ are locally
equi-Lipschitz on $G$. To obtain local
compactness, it suffices to prove the following anchoring property.

\begin{proposition}\label{anchoring}
Let $\Omega_i$ be thin-tube-like domains defined in~\eqref{definition of thin-tube-like domains}, $b_i$ the projection of ground-states defined in ~\eqref{definition of bi}. Then $\lim_{i\to \infty}-\epsilon_i\log b_i(o)=0$.
\begin{proof}
Fix $r_0>0$ such that $B_{r_0}(o)\Subset G$.
For every $r\in(0,r_0)$, by
Lemma~\ref{eigenvalue estimate},
Proposition~\ref{transverse approximation}-(i),
and the volume comparison, we have
\[
    \lim_{i\to\infty}\epsilon_i^{n-k}
    \int_{B_r(o)}b_i^2\,d\mathrm{vol}_B=1.
\]
By the integral mean value theorem, there exists
$x_i\in B_r(o)$ such that
\[
    b_i^2(x_i)=\frac{1}{\operatorname{vol}_B(B_r(o))}
    \int_{B_r(o)}b_i^2\,d\mathrm{vol}_B.
\]
Consequently, $-\epsilon_i\log b_i(x_i)\to 0$.
On the other hand, by
Proposition~\ref{asymptotics on the base to the separation of variables}-(i),
$-\epsilon_i\log b_i$ is uniformly Lipschitz
on $B_{r_0}(o)$. Hence
\(
    \limsup_{i\to\infty}|\epsilon_i\log b_i(o)|
    \leq Cr,
\)
where $C$ only depends on $(M,g,D,a)$.
Since $r>0$ is arbitrary, the assertion follows.
\end{proof}\end{proposition}
Combining Agmon's method~\cite{MR824986} with the fiberwise Poincar\'e inequality, we obtain a weighted $L^2$ estimate in terms of the Agmon distance.
\begin{proposition}[Weighted $L^2$-estimate]\label{weighted L2 estimate}    
Let $\Omega_i$ be thin-tube-like domains defined in~\eqref{definition of thin-tube-like domains}, $b_i$ the projection of ground-states defined in ~\eqref{definition of bi}, $S$ the Agmon distance defined in~\eqref{definition of Agmon distance}. Given any $0<\theta<1$, we have
    \[
    \limsup_{i\to \infty}\epsilon_i\log||e^{(1-\theta)S/\epsilon_i}b_i||_{L^2(G)}\leq 0.
    \]

\begin{proof}
Set $\Phi_i=(1-\theta)S\circ\pi$ and
$w_i=e^{\Phi_i/\epsilon_i}u_i$. 
By the normalization of $\varphi_x$,
the Cauchy--Schwarz inequality, and the
uniform Fermi volume comparison,
\[
\|e^{(1-\theta)S/\epsilon_i}b_i\|_{L^2(G)}^2
\leq C\epsilon_i^{-(n-k)}
\|w_i\|_{L^2(\Omega_i)}^2.
\]
Thus it suffices to estimate the weighted
$L^2$ norm of $u_i$.

We show that this estimate reduces to
controlling the weighted mass near $o$.
Fix $r>0$ such that $\overline{B_r(o)}\subset G$.
Since $V$ is bounded on $\overline{D}$, $S$ is Lipschitz and hence bounded. Hence, $\Phi_i$ is also bounded and Lipschitz,
and $w_i\in W^{1,2}_0(\Omega_i)$.

To control the weighted mass away from $o$,
we first derive the Agmon identity.
Since $\Phi_i$ is bounded and Lipschitz,
$e^{2\Phi_i/\epsilon_i}u_i
\in W^{1,2}_0(\Omega_i)$.
Testing $-\Delta_g u_i=\lambda_i u_i$
against this function and using
$w_i=e^{\Phi_i/\epsilon_i}u_i$, we obtain
\[
\epsilon_i^2\int_{\Omega_i}|\nabla w_i|^2
-\int_{\Omega_i}|\nabla\Phi_i|^2w_i^2
=\epsilon_i^2\int_{\Omega_i}
\left\langle\nabla u_i,
\nabla(e^{2\Phi_i/\epsilon_i}u_i)\right\rangle=\epsilon_i^2\lambda_i
\int_{\Omega_i}w_i^2.
\]
Together with Lemmas~\ref{fiberwise Poincare}
and~\ref{eigenvalue estimate}, it gives
\[
\int_{\Omega_i}
(c_\theta V\circ\pi-C_\theta\epsilon_i)w_i^2
\leq0,
\]
where $c_\theta=2\theta-\theta^2>0,$
and we used $|\nabla_BS|^2\leq V$
and the uniform Fermi metric comparison.
Since $V$ has a unique zero at $o$,
it has a positive lower bound on
$\overline D\setminus B_r(o)$.
Thus the coefficient above is uniformly
positive outside $\pi^{-1}(B_r(o))$
for sufficiently large $i$, while it is
bounded below by $-C_\theta\epsilon_i$
inside. Splitting the integral accordingly,
we obtain
\[
\int_{\Omega_i\setminus\pi^{-1}(B_r(o))}w_i^2
\leq C_{\theta,r}\epsilon_i
\int_{\Omega_i\cap\pi^{-1}(B_r(o))}w_i^2.
\]
Consequently, the full weighted norm is
controlled by its restriction to
$\pi^{-1}(B_r(o))$.

It remains to estimate the weighted mass
near $o$. Set $s_r=\sup_{B_r(o)}S$.
Since $\|u_i\|_{L^2(\Omega_i)}=1$,
we have
\[
\|w_i\|_{L^2(\Omega_i)}^2
\leq (1+C_{\theta,r}\epsilon_i)
e^{2(1-\theta)s_r/\epsilon_i}.
\]
Combining this with the first inequality
and taking logarithms gives
\[
\limsup_{i\to\infty}\epsilon_i\log
\|e^{(1-\theta)S/\epsilon_i}b_i\|_{L^2(G)}
\leq (1-\theta)s_r.
\]
Finally, $s_r\to0$ as $r\to0$, since
$S(o)=0$ and $S$ is continuous.
This completes the proof.
\end{proof}
\end{proposition}

We now establish the logarithmic Agmon asymptotics for thin-tube-like domains. The two bounds are obtained from the limiting eikonal inequality and the weighted $L^2$ estimate, respectively; see also Simon~\cite[Theorem 2.3 and Section 4]{MR750717} for the corresponding asymptotics for Schr\"odinger operators in Euclidean space.
\begin{theorem}[Logarithmic Agmon Asymptotics]\label{Agmon Asymptotics}
Let $\Omega_i$ be thin-tube-like domains defined in~\eqref{definition of thin-tube-like domains}, $u_i$ the $L^2$-normalized positive ground-states on $\Omega_i$, $d^{G}_{V}(o,x)$ and $d^{D}_{V}(o,x)$ the Agmon distance defined in \eqref{definition of Agmon distance} with respect to $G$ and $D$. If $d^{G}_V(o,x)=d_{V}^D(o,x)$ for every $x\in G$, then
$-\epsilon_i\log (u_{i}|_{G})$ converges to $S(x):=d^{D}_{V}(o,x)$ in $L^{\infty}_{loc.}(G)$,.
\begin{proof}
Let $G'\Subset G$ be a relatively compact open subset. By Proposition~\ref{transverse approximation}-(ii), in order to show $-\epsilon_i\log u_i$ converges to $S$ uniformly on $G'$, it suffices to show $-\epsilon_i\log b_i$ converges to $S$ uniformly on $G'$.
By Proposition~\ref{asymptotics on the base to the separation of variables}-(i) and Proposition~\ref{anchoring}, $-\epsilon_i\log b_i$ is uniformly equicontinuous and uniformly bounded. By the Arzel\'a-Ascoli Theorem, $-\epsilon_i\log b_i$ subsequentially converges to a locally Lipschitz function $f$ on $G$ in $L^\infty_{loc.}$. Notice that the convergence of $f_i:=-\epsilon_i\log b_i$ to $f$ follows if we can show $f=S$ for every such subsequential limit $f$. 

Notice that $f(o)=0$ by Proposition~\ref{anchoring}. We are going to show $f\leq S$ by the path integral. By the uniform convergence and equicontinuity, passing to a subsequence if necessary, $\nabla f_i$ converges to $\nabla f$ weakly in $L^2_{loc.}(TG)$. For every non-negative test function $\chi\in C^\infty_0(G)$, we have 
\[
    0\leq \int_{G}\chi |\nabla f_i-\nabla f|^2=\int_{G}\chi|\nabla f_i|^2-2\chi\langle \nabla f_i,\nabla f \rangle+\chi|\nabla f|^2.
\]
By the weak convergence, we have $\int_{G}\chi |\nabla f|^2\leq \liminf_{i\to \infty}\int_{G}\chi |\nabla f_i|^2$. On the other hand, by Proposition~\ref{asymptotics on the base to the separation of variables}, $|\nabla f_i|^2-\epsilon_i\Delta_{B}f_i=V+h_i$ for some $h_i\to 0$ locally uniformly. Using integration by parts, we have 
\[
    \liminf_{i\to \infty}\int_{G}\chi |\nabla f_i|^2=\liminf_{i\to \infty}\int_{G}\chi(V+h_i)-\epsilon_i\int_{G}\langle \nabla\chi,\nabla f_i \rangle=\int_{G}\chi V.
\]
Therefore, we have $\int_{G}\chi |\nabla f|^2\leq \int_{G}\chi V$ for every non-negative test function $\chi\in C^\infty_0(G)$, and hence $|\nabla f|^2\leq V$ almost everywhere. Now, consider the convolution $f_\delta:=f*\eta_{\delta}$ by mollifier $\eta_{\delta}$ in exponential coordinate. By the dominated convergence theorem, $\nabla f_\delta=\nabla f*\eta_{\delta}$. Given any $x\in G$ and any smooth curve $\gamma:[0,1]\to G$ from $o$ to $x$,
\begin{align*}
    f(x)&=f(x)-f(o)=\lim_{\delta\to 0}f_\delta(x)-f_\delta(o)\leq \liminf_{\delta\to 0}\int_{0}^{1}|\nabla f_\delta(\gamma(s))|\cdot |\gamma'| dt\\
    &\leq \liminf_{\delta\to 0}\int_{0}^{1}\sqrt{V}*\eta_{\delta}|\gamma'|dt=\int_{0}^{1}\sqrt{V}|\gamma'|dt.
\end{align*}
since the metric distorsion tends to zero as $\delta\to 0$. Taking the infimum over all such curves $\gamma$, we have 
$f\leq S$.

To prove $f\geq S$, similar to the integrating factor method used in the separation of variables, we consider functions $w_i(x):=e^{(1-\theta)S(x)/\epsilon_i}b_i(x)$ for any given $0<\theta<1$. By Corollary~\ref{elliptic interior estimate}, on every relatively compact $G'\Subset G$, we have 
\[
    |w_i(x)|\leq e^{(1-\theta)\frac{S(x)}{\epsilon_i}}C\epsilon_i^{-k/2}||b_i||_{L^2(B_{\epsilon_i}(x))}=C\epsilon_i^{-k/2}||e^{(1-\theta)\frac{S(x)-S(y)}{\epsilon_i} }w_i||_{L^2(B_{\epsilon_i}(x))}
\]
for some $C$ depending only on $G'$. Notice that the Agmon distance $S$ is locally Lipschitz since $V$ is locally bounded. Therefore, $|w_i(x)|\leq C'\epsilon_i^{-k/2}
\|w_i\|_{L^2(B_{\epsilon_i}(x))}
\leq C'\epsilon_i^{-k/2}\|w_i\|_{L^2(G)}$. Now, taking the logarithm for this inequality, and combining Proposition~\ref{weighted L2 estimate} and the fact $\lim_{\epsilon\to 0^+}\epsilon\log \epsilon=0$, we have $\limsup_{i\to \infty}\epsilon_i\log w_i\leq 0$, and hence 
\[
    f=\lim_{i\to \infty}-\epsilon_i\log b_i\geq (1-\theta)S-\limsup_{i\to \infty}\epsilon_i\log w_i\geq (1-\theta)S.
\]
Therefore, we prove $f\geq S$ by letting $\theta\to 0$. Combining the inequality $f\leq S$ obtained above, $f=S$, and the convergence of the entire sequence follows from the existence and uniqueness of such subsequential limit.
\end{proof}
\end{theorem}

We now use the approximate Schr\"odinger equation for $b_i$
to study the corresponding Dirichlet ground state on the base using concave-power supersolution construction, as in the work of
Pinchover~\cite{MR1072906}.
A comparison with powers of $b_i$ gives one side of the
logarithmic estimate, while the other follows from the
usual path-integral argument.

\begin{corollary}[Transfer to the Schr\"odinger equation]
\label{Schrodinger logarithmic transfer} Adapt the setting in Theorem~\ref{Agmon Asymptotics}.
Let $o\in G_0\Subset G$ be a smooth relatively compact domain in $G$ such that $d^{G_0}_{V}(o,x)=S(x)$ for every $x\in G_0$, $\psi_i>0$ be the first Dirichlet eigenfunction of
$-\epsilon_i^2\Delta_B+V$ on $G_0$, normalized by
$\max_{G_0}\psi_i=1$. Then $-\epsilon_i\log\psi_i\longrightarrow S$ in $L^\infty_{loc.}(G_0)$.
\begin{proof}
Write $H_i=-\epsilon_i^2\Delta_B+V$ and
$H_i\psi_i=e_i\psi_i$. Since $V$ has a smooth
minimum at $o$, the Rayleigh quotient of a test
function supported in a ball of radius
$\sqrt{\epsilon_i}$ around $o$ gives
\(
 0\leq e_i\leq C\epsilon_i.
\)
for some constant $C>0$.
Set $f_i:=-\epsilon_i\log b_i$ as in the proof of Theorem~\ref{Agmon Asymptotics} and $F_i=-\epsilon_i\log\psi_i$.

We first establish the anchoring and local compactness of $F_i$.
At a maximum point $x_i$ of $\psi_i$, the eigenfunction
equation gives $V(x_i)\leq e_i$. Since $V$ has a unique
zero at $o$, we have $x_i\to o$ and $F_i(x_i)=0$.
By rescaling the Schr\"odinger equation on
balls of radius $\epsilon_i$, the interior
elliptic gradient estimate and Harnack
inequality give, for every $K\Subset G_0$,
\[
 |\nabla_BF_i|\leq C_K\qquad\text{on }K.
\]
In particular, $F_i(o)\to0$. The functions $F_i$
are thus locally equi-Lipschitz and locally uniformly
bounded. By Arzel\`a--Ascoli, each subsequence has a
further subsequence converging locally uniformly to
a locally Lipschitz function $F$ with $F(o)=0$.

We next show that $F\geq S$ using comparison.
By Proposition~\ref{asymptotics on the base to the separation of variables}-(ii),
\[
 H_i b_i=r_i b_i,\qquad
 \|r_i\|_{L^\infty(G_0)}\leq C\epsilon_i.
\]
For every fixed $p>0$, direct differentiation gives
\[
 \frac{(H_i-e_i)b_i^p}{b_i^p}
 =(1-p)V+pr_i-p(p-1)\epsilon_i^2
 |\nabla_B\log b_i|^2-e_i.
\]
Fix $0<p<1$ and $r>0$ with
$\overline{B_r(o)}\subset G_0$.
Since $V$ is bounded below by a positive constant
on $\overline{G_0}\setminus B_r(o)$, $b_i^p$ is a
strict supersolution of $H_i-e_i=-\epsilon_i^2\Delta_{B}+(V-e_i)$ there for
sufficiently large $i$. 
Moreover, $V-e_i>0$ on
$G_0\setminus\overline{B_r(o)}$, so the
maximum principle applies to $H_i-e_i$.

In particular, we compare $\psi_i$ with $b_i^p$
on $G_0\setminus\overline{B_r(o)}$.
Since $\psi_i=0$ on $\partial G_0$,
it suffices to choose $C_{i,r}>0$
such that the comparison holds on
the inner boundary $\partial B_r(o)$.
We therefore set
\(
C_{i,r}
=\max_{\partial B_r(o)}
\frac{\psi_i}{b_i^p}.
\)
Since $b_i^p$ is a supersolution,
the maximum principle gives
\[
\psi_i\leq C_{i,r}b_i^p
\quad\text{on }G_0\setminus B_r(o).
\]
Taking logarithms and recalling
$F_i=-\epsilon_i\log\psi_i$ and
$f_i=-\epsilon_i\log b_i$, we obtain
\(
F_i\geq pf_i-\epsilon_i\log C_{i,r}.
\)
Moreover, since $\psi_i\leq1$,
\[
\epsilon_i\log C_{i,r}
=\max_{\partial B_r(o)}(-F_i+pf_i)
\leq p\max_{\partial B_r(o)}f_i
\longrightarrow
p\max_{\partial B_r(o)}S.
\]
Consequently, for every locally uniform
subsequential limit $F$ of $F_i$, we have
\(
F(x)\geq pS(x)
-p\max_{\partial B_r(o)}S
\)
for every $x\in G_0\setminus\overline{B_r(o)}$.
Since $S(o)=0$ and $S$ is continuous,
letting $r\to0$ and then $p\uparrow1$ gives $F(x)\geq S(x)$ for every $x\in G_0$.

For the reverse inequality, the Schr\"odinger
equation gives
\[
|\nabla_BF_i|^2-\epsilon_i\Delta_BF_i=V-e_i.
\]
Since $e_i\to0$, the same argument as in the
proof of Theorem~\ref{Agmon Asymptotics}
shows that every locally uniform subsequential
limit $F$ satisfies $|\nabla_BF|^2\leq V$
almost everywhere. Since $F(o)=0$,
the path integral argument gives
\[
F(x)\leq d_V^{G_0}(o,x)=S(x).
\]
Combining this with the preceding lower bound,
we obtain $F=S$. Thus $F_i\to S$ locally
uniformly on $G_0$.
\end{proof}
\end{corollary}

\section{Failure of Quasi-Concavity}

In this section, we construct strictly convex domains whose first Dirichlet eigenfunctions are not log-concave on manifolds with curvature anisotropy. Our strategy is to consider a family of thin tubular domains $\Omega_i$ collapsing onto a domain in a totally geodesic submanifold $B$. Similar constructions involving thin tubes have been studied in \cite{MR4386445,MR2796223}. The key observation is that log-concavity implies geodesic convexity of the negative logarithm, which is preserved under $\mathcal{C}^0$-convergence. Therefore, it suffices to show that the limiting function obtained in Theorem~\ref{Agmon Asymptotics} fails to be geodesically convex, which implies the failure of log-concavity of the first eigenfunctions on $\Omega_i$ for sufficiently large $i$.

Curvature anisotropy plays a crucial role in our construction. More precisely, we consider a totally geodesic submanifold $B^k\subset (M^n,g)$, where $2\leq k<n$, with constant sectional curvature $\kappa>0$. We assume that there exists $0<\rho<\kappa$ such that the Jacobi operator $\mathcal{R}_{\nu}(X):=R(X,\nu)\nu$ satisfies
\begin{equation}\label{Jacobi operator condition}
    \langle \mathcal{R}_{\nu}(X),X\rangle\leq \rho
\end{equation}
for every $p\in B$ and unit vectors $X\in T_pB$ and $\nu\in N_pB$. Under this assumption, we construct strictly convex domains whose first Dirichlet eigenfunctions are not log-concave (Theorem~\ref{Failure of Log-Concavity with curvature anisotropy}). We then show that such submanifolds exist in locally symmetric manifolds with nonnegative, nonconstant sectional curvature, as well as for a family of metrics $g_\delta$ converging smoothly to the round metric $g_{\mathbb{S}^n}$ for $n\geq 3$. These results establish Theorem~\ref{counterexamples on locally symmetric space} and Theorem~\ref{Cinfty instability of log-concavity}.

The remainder of this section is organized as follows. In Section~\ref{Construction of Convex Thin Domains}, we construct strictly convex thin tubular domains with a prescribed height function satisfying a concavity condition~\eqref{concavity condition for height function} on an interior region (Proposition~\ref{prop:convex-thin-tubes}). In Section~\ref{Non-Convexity of Agmon Distance}, we use the curvature anisotropy assumption to construct a height function satisfying that concavity condition while ensuring that the associated Agmon distance is not geodesically convex (Proposition~\ref{prop:nonconvex-agmon}). Finally, we prove our main theorem using these constructions in Section~\ref{subsec:applications}.

\subsection{Construction of Convex Thin Domains}\label{Construction of Convex Thin Domains}
In this subsection, we construct strictly convex thin tubular domains $\Omega_\epsilon$ with prescribed height $\epsilon a$ on an interior region $G\Subset D$, where the convexity of tubular neighborhoods has been studied
in various settings\cite{MR3089399,MR3098469}
Here, we consider a height function $a:\overline{D}\to\mathbb{R}^+$ satisfying
\begin{equation}\label{concavity condition for height function}
\operatorname{Hess}_{B}a(X,X)
+a(x)\langle R_M(X,\nu)\nu,X\rangle<0
\end{equation}
for every $x\in \overline{D}$ and unit vectors $X\in T_xB$ and $\nu\in N_xB$. The construction consists of a thin tubular region with strictly convex lateral boundary, completed by convex caps. 
We first establish the convexity of the lateral boundary
by adapting the geodesic-variation argument of
Abardia--Gallego \cite[p.8]{MR3098469}
in their original arXiv preprint.
\begin{lemma}\label{Convexity for thin tubes}
    Assume the concavity of height function~\eqref{concavity condition for height function}. Then there exists $\epsilon_0>0$ such that for every $\epsilon<\epsilon_0$, the lateral boundary $\Sigma_\epsilon:=\bigcup_{x\in D}\{\operatorname{exp}^{\perp}_{x}(\partial B_{\epsilon a(x)}(0))\}$ of $T_\epsilon:=\bigcup_{x\in D}\{\operatorname{exp}^{\perp}_{x}(\overline{B_{\epsilon a(x)}(0)})\}$ is strictly convex.
\begin{proof}
We first establish the uniform convergence of the
rescaled second fundamental forms.
Fix $x\in D$, a unit vector $\nu\in N_xB$,
and $X\in T_xB$, $Z\in N_xB\cap\nu^\perp$.
Consider the variation
$\Gamma(s,t)=\exp_{c(s)}^\perp(t\,a(c(s))\nu(s))$,
where $c$ is a geodesic with $c'(0)=X$ and
$\nu(s)$ follows a great circle in a normal-parallel
frame with $\nabla_s^\perp\nu(0)=Z$.
Set $W_\epsilon=\partial_s\Gamma(0,\epsilon)$.
Since $B$ is totally geodesic,
$D_s\partial_s\Gamma(0,0)=0$.
Taylor's theorem gives
\[
    D_s\partial_s\Gamma(0,\epsilon)
    =\epsilon D_tD_s\partial_s\Gamma(0,0)
    +O(\epsilon^2)(|X|^2+|Z|^2).
\]
Moreover, the outward unit normal satisfies
$N_\epsilon=\nu+O(\epsilon)$.
Here vectors are identified by parallel transport
along the normal geodesic. By smooth dependence
on the initial data and compactness of $\overline{D}$, all estimates
are uniform for $x\in\overline D$, unit $\nu$,
and $|X|^2+|Z|^2=1$.
Consequently,
\[
\epsilon^{-1}\mathrm{II}_{\Sigma_\epsilon}
(W_\epsilon,W_\epsilon)
={}-\langle D_tD_s\partial_s\Gamma(0,0),\nu\rangle
+O(\epsilon)(|X|^2+|Z|^2).
\]

We now compute the limiting quadratic form and
verify its positivity.
By torsion-freeness and the curvature identity,
$D_tD_s\partial_s=D_s^2\partial_t+
R_M(\partial_t,\partial_s)\partial_s$.
At $t=0$, we have $\partial_s=c'(s)$ and
$\partial_t=a(c(s))\nu(s)$.
Since $c$ is a geodesic in the totally geodesic
submanifold $B$ and
$(\nabla_s^\perp)^2\nu(0)=-|Z|^2\nu$,
we obtain
$\langle D_s^2\partial_t,\nu\rangle
=\operatorname{Hess}_Ba(X,X)-a|Z|^2$.
The curvature term satisfies
$\langle R_M(\partial_t,\partial_s)\partial_s,\nu\rangle
=a\langle R_M(X,\nu)\nu,X\rangle$.
Therefore,
\[
\epsilon^{-1}\mathrm{II}_{\Sigma_\epsilon}
(W_\epsilon,W_\epsilon)
={}-\operatorname{Hess}_Ba(X,X)
-a\langle R_M(X,\nu)\nu,X\rangle
+a|Z|^2
+O(\epsilon)(|X|^2+|Z|^2).
\]
By the concavity condition, the positivity of $a$,
and compactness, the limiting quadratic form is
uniformly positive definite.
Since every tangent vector to $\Sigma_\epsilon$
arises from such a variation, the uniform estimate
implies $\mathrm{II}_{\Sigma_\epsilon}>0$
for all sufficiently small $\epsilon>0$.
\end{proof}
\end{lemma}

We next construct convex cap regions by ellipsoid-type height functions while preserving the diameter.
\begin{lemma}
\label{lem:convex-caps}
Let $B^k\subset(M^n,g)$ be an embedded totally
geodesic submanifold, where $1\leq k<n$.
Let $D\Subset B$ be a smoothly strongly geodesically convex bounded
domain with strictly convex boundary. Assume $\operatorname{diam}_B(D)=\operatorname{diam}_M(D)$.
Then there exists a positive smooth
function $b:D\to\mathbb R^+$, tending
to zero at $\partial D$, such that
\[
    C=\bigcup_{x\in D}
    \exp_x^\perp(B_{b(x)}(0))
\]
has $\operatorname{diam}_M(C)=\operatorname{diam}_B(D)$ and smooth boundary, which is strictly
convex near $\partial D$.
\begin{proof}
Let $\psi$ be a smooth function defined near $\overline{D}$ such that $\psi$ is the signed distance function near $\partial D$ and $D=\psi^{-1}(\mathbb{R}^-)$. Consider the region $C$ defined by $F:=\psi(x)+\theta |v|^2<0$ in the Fermi coordinate $(x,v)$ along $B$ for some sufficiently large $\theta$. Then $C$ is a smooth domain by the implicit function theorem, and it can be written as the above form with the height function $b:=\sqrt{-\psi/\theta}$.

At each tip $(x,0)$ with $x\in\partial D$, we have
$T_{(x,0)}\partial C=T_x\partial D\oplus N_xB$.
Since $B$ is totally geodesic and $\psi\circ \pi$ is constant along normal geodesic,
$\operatorname{Hess}_M(\psi\circ\pi)$ agrees with
$\operatorname{Hess}_B\psi$ in horizontal directions,
while its vertical and mixed components vanish.
Moreover, since $r^2=dr^2=0$ along $B$ and
$r^2(\exp_x^\perp(tV))=t^2|V|^2$, we obtain
$\operatorname{Hess}_M r^2=2g_N$ along $B$.
Consequently,
\[
    \operatorname{Hess}_M F(X+V,X+V)
    =\operatorname{Hess}_B\psi(X,X)
    +2\theta|V|^2>0
\]
for every nonzero $X+V\in T_{(x,0)}\partial C$,
by the strict convexity of $\partial D$. Therefore, the strict convexity persists in a
neighborhood of the tips by continuity
and compactness.

It remains to verify the diameter equality.
Write $\delta(x)=d_B(x,\partial D)$ and $d:=\operatorname{diam}_{B}D$. By strong geodesic convexity, extending the
minimizing geodesic through $x,y\in D$ to
$\partial D$ gives
\[
    d_B(x,y)+\delta(x)+\delta(y)\le \operatorname{diam}_B(D).
\]
Consequently,
\(
    d^2-d_B(x,y)^2
    \ge d(\delta(x)+\delta(y)).
\)

On the other hand, since $B$ is totally
geodesic, the first variation of the energy
of a minimizing geodesic under normal
endpoint perturbations vanishes.
By compactness of $\overline D$ and smooth dependence
of the energy on the normal endpoint variations,
a uniform Taylor estimate gives
\[
d_M(\exp_x^\perp v,\exp_y^\perp w)^2
\le d_B(x,y)^2+C(|v|^2+|w|^2)
\]
for sufficiently small $v,w$.
Since $-\psi(x)\le A\delta(x)$ on $D$ for some $A>0$,
for any two points $p=\operatorname{exp}^\perp_{x}(v),q=\operatorname{exp}^\perp_{y}(w)\in C$, $|v|^2\leq A\delta(x)/\theta$ and $|w|^2\leq A\delta(y)/\theta$, and hence 
\[
    d_M(p,q)^2
    \le d^2-\left(d-\frac{CA}{\theta}\right)
    (\delta(x)+\delta(y))
    \le d^2
\]
when $\theta$ is sufficiently large.
Since $D\subset C$ and
$\operatorname{diam}_M(D)=d$, we conclude
\(
    \operatorname{diam}_M(C)=d.
\)
\end{proof}
\end{lemma}

By combining the convex defining function construction
in \cite{MR2844439} with the regularized maximum technique
in \cite{MR4702264}, we smooth the corners
of the intersection of the thin tubular and cap regions,
obtaining smooth strictly convex domains with prescribed
height functions on $G$.
\begin{proposition}[Construction of convex thin-tube-like domains]
\label{prop:convex-thin-tubes}
Let $(M^m,g)$ be a smooth Riemannian manifold and
$B^k\subset M$ an embedded totally geodesic submanifold,
where $2\leq k<m$. Let $D\Subset B$ be a relatively compact smooth strongly geodesically convex domain with strictly convex boundary containing a fixed point $o\in B$ of diameter $d=\operatorname{diam}_B(D)=\operatorname{diam}_M(D)$, $a:\overline{D}\to \mathbb{R}^+$ a smooth height function satisfying the concavity condition~\eqref{concavity condition for height function}. Then, for every connected relatively compact domain
$G\Subset D$ and every sufficiently small $\epsilon>0$,
there exists a smooth domain 
$\Omega_\epsilon\Subset M$ with strict convex boundary such that
\[
    \Omega_\epsilon
    \subset
    \bigcup_{x\in D}
    \exp_x^\perp(B_{\epsilon a(x)}(0)),  \text{ and }\Omega_\epsilon\cap\pi^{-1}(x)
    =\exp_x^\perp(B_{\epsilon a(x)}(0))
\]
for every $x\in G$. Moreover, $\operatorname{diam}(\Omega_\epsilon)=d$.
\begin{proof}

Let $C$ be the cap from Lemma~\ref{lem:convex-caps}
and $T_\epsilon$ the thin tube from the preceding lemma.
The lateral boundary $\Sigma_\epsilon$ of $T_\epsilon$
intersects $\partial C$ precisely where $b=\epsilon a$.
Since $b>0$ on $D$ and $b\to0$ at $\partial D$,
the intersection lies arbitrarily close to
$\partial D$ as $\epsilon\to0$.
Thus, for sufficiently small $\epsilon$,
both boundaries are strictly convex near their
intersection, which is disjoint from
$\pi^{-1}(\overline G)$.
They also intersect transversely for sufficiently small $\epsilon$, since
$d\psi+2\theta\epsilon^2a\,da\neq0$
near $\partial D$, where
$C=\{\psi\circ\pi+\theta r^2<0\}$.

Fix such an $\epsilon$, and let $\rho_1,\rho_2$
be the signed distance functions of the two
boundaries, negative in the corresponding domains.
For a fixed $K>0$, define
$\widetilde\rho_i=\rho_i+K\rho_i^2$.
Since $\rho_i$ is the signed distance function,
on the corresponding boundary we have
\[
    \operatorname{Hess}\widetilde\rho_i
    =\mathrm{II}_i\oplus 2K>0,
\]
where $\mathrm{II}_i$ denotes the second fundamental
form of the corresponding hypersurface.
By continuity and compactness, both modified
defining functions have positive definite Hessians
in a sufficiently small neighborhood $U$ of
$E:=\Sigma_\epsilon\cap\partial C$.
Since $E$ is disjoint from both $B$ and
$\pi^{-1}(\overline G)$, we may choose $U$
to be disjoint from both sets.

Choose a smooth, nonnegative, even function $\chi$
supported in $(-1,1)$ with integral one.
For $\tau>0$, set
$\chi_\tau(t)=\tau^{-1}\chi(t/\tau)$ and
$h_\tau(s):=(|\cdot|*\chi_{\tau})(s)=\int_{\mathbb R}|s-t|\chi_\tau(t)\,dt$.
Define
\[
    \mathcal M_\tau(s,t)
    =\frac{s+t+h_\tau(s-t)}{2}.
\]
Since $h_\tau$ is smooth and convex, with
$|h_\tau'|\leq1$, the function $\mathcal M_\tau$
is smooth, convex, and nondecreasing in each variable.
Moreover, $\mathcal M_\tau\geq\max\{s,t\}$,
with equality whenever $|s-t|\geq\tau$.

Define $\Phi_\epsilon
=\mathcal M_\tau(\widetilde\rho_1,\widetilde\rho_2)$
on $U$. Then chain rule gives
\[
\operatorname{Hess}\Phi_\epsilon
={}w\operatorname{Hess}\widetilde\rho_1
+(1-w)\operatorname{Hess}\widetilde\rho_2
+\frac12h_\tau''(\widetilde\rho_1-\widetilde\rho_2)
d(\widetilde\rho_1-\widetilde\rho_2)^{\otimes2}
\]
where 
$w=(1+h_\tau'(\widetilde\rho_1-\widetilde\rho_2))/2$.
Since $0\leq w\leq1$, $h_\tau''\geq0$,
and both modified defining functions have
positive definite Hessians, we obtain
$\operatorname{Hess}\Phi_\epsilon>0$ on $U$.
Since the two hypersurfaces intersect transversely,
$d\widetilde\rho_1$ and $d\widetilde\rho_2$
remain linearly independent in a sufficiently
small neighborhood of $E$. Hence
$d\Phi_\epsilon
=w\,d\widetilde\rho_1+(1-w)d\widetilde\rho_2
\neq0$.
Thus $\{\Phi_\epsilon=0\}$ is a smooth
strictly convex hypersurface.

Now, choose a neighborhood $V$ of $E$ with
$\overline V\subset U$.
Since $E$ is the common zero set of
$\widetilde\rho_1$ and $\widetilde\rho_2$
in $U$, compactness and the properties of
$\mathcal M_\tau$ imply that, for sufficiently
small $\tau>0$,
\[
    \{\Phi_\epsilon<0\}
    =T_\epsilon\cap C
    \qquad\text{on }U\setminus V.
\]
We can therefore replace $T_\epsilon\cap C$
inside $U$ by $\{\Phi_\epsilon<0\}$,
retaining the original domain outside $V$.
The two descriptions agree on their overlap,
so they define a domain with smooth strictly
convex boundary. Moreover,
$\mathcal M_\tau\geq\max$ ensures that the
resulting domain is contained in
$T_\epsilon\cap C$.

Finally, since $D\subset \Omega_\epsilon\subset C$,
\(
    \operatorname{diam}_B(\overline{D})\leq \operatorname{diam}_M(\Omega_\epsilon)
    \leq\operatorname{diam}_B(\overline{D}),
\)
and hence $\operatorname{diam}(\Omega_\epsilon)=d$.
\end{proof}
\end{proposition}

\begin{figure}[htbp]
\centering
\definecolor{tubeedge}{RGB}{45,103,156}
\definecolor{capedge}{RGB}{184,111,43}
\definecolor{glueedge}{RGB}{36,119,107}
\begin{tikzpicture}[
    x=0.72cm,y=1cm,
    line cap=round,line join=round,
    title/.style={font=\small},
    axis/.style={gray!65,densely dashed,line width=.55pt},
    tube/.style={tubeedge,line width=.9pt},
    capline/.style={capedge,line width=.9pt},
    glued/.style={glueedge,line width=1.05pt}
]
\pgfmathdeclarefunction{tubeheight}{1}{%
  \pgfmathparse{0.31+0.12*(1-(#1/2.30)^2)}%
}
\pgfmathdeclarefunction{capheight}{1}{%
  \pgfmathparse{0.72*sqrt(max(0,1-(#1/2.30)^2))}%
}
\pgfmathdeclarefunction{softabs}{1}{%
  \pgfmathparse{ifthenelse(abs(#1)>=0.15,abs(#1),
       3*0.15/8 + 3*(#1)^2/(4*0.15) - (#1)^4/(8*0.15^3))}%
}
\pgfmathdeclarefunction{finalheight}{1}{%
  \pgfmathparse{(tubeheight(#1)+capheight(#1)
                      -softabs(tubeheight(#1)-capheight(#1)))/2}%
}

\begin{scope}[shift={(0,0)}]
  \node[title] at (0,1.06) {\textbf{(a)} Thin tube $T_\epsilon$};
  \fill[tubeedge!11]
    plot[domain=-2.30:2.30,samples=110] (\x,{tubeheight(\x)})
    -- plot[domain=2.30:-2.30,samples=110] (\x,{-tubeheight(\x)}) -- cycle;
  \draw[tube] plot[domain=-2.30:2.30,samples=110] (\x,{tubeheight(\x)});
  \draw[tube] plot[domain=-2.30:2.30,samples=110] (\x,{-tubeheight(\x)});
  \draw[tubeedge!70,densely dotted] (-2.30,-.31)--(-2.30,.31);
  \draw[tubeedge!70,densely dotted] ( 2.30,-.31)--( 2.30,.31);
  \draw[axis] (-2.48,0)--(2.48,0);
  \node[font=\scriptsize,anchor=west,gray!75!black] at (2.48,.04) {$B$};
  \draw[<->,tubeedge!80!black,thin] (-.67,0)--(-.67,{tubeheight(-.67)});
  \node[font=\scriptsize,anchor=west] at (-.57,.24) {$\epsilon a(x)$};
  \draw[gray!75,thin] (-1.02,-.66)--(-1.02,-.72)--(1.02,-.72)--(1.02,-.66);
  \node[font=\scriptsize,below] at (0,-.73) {$G$};
  \draw[gray!65,thin] (-2.30,-1.10)--(-2.30,-1.16)--(2.30,-1.16)--(2.30,-1.10);
  \node[font=\scriptsize,gray!75!black,below] at (0,-1.16) {$D$};
\end{scope}

\begin{scope}[shift={(5.55,0)}]
  \node[title] at (0,1.06) {\textbf{(b)} Cap region $C$};
  \fill[capedge!12]
    plot[domain=-2.30:2.30,samples=130] (\x,{capheight(\x)})
    -- plot[domain=2.30:-2.30,samples=130] (\x,{-capheight(\x)}) -- cycle;
  \draw[capline] plot[domain=-2.30:2.30,samples=130] (\x,{capheight(\x)});
  \draw[capline] plot[domain=-2.30:2.30,samples=130] (\x,{-capheight(\x)});
  \draw[axis] (-2.48,0)--(2.48,0);
  \node[font=\scriptsize,anchor=west,gray!75!black] at (2.48,.04) {$B$};
  \node[font=\scriptsize,capedge!80!black] at (0,.33) {$b(x)$};
  \fill[capedge] (-2.30,0) circle (1.2pt) (2.30,0) circle (1.2pt);
  \node[font=\scriptsize,below] at (-2.30,-.79) {$\partial D$};
  \node[font=\scriptsize,below] at ( 2.30,-.79) {$\partial D$};
  \node[font=\scriptsize,gray!75!black] at (0,-1.41) {$b\longrightarrow0$ at $\partial D$};
\end{scope}

\begin{scope}[shift={(11.10,0)}]
  \node[title] at (0,1.06) {\textbf{(c)} Glued domain $\Omega_\epsilon$};
  \fill[glueedge!12]
    plot[domain=-2.30:2.30,samples=200] (\x,{finalheight(\x)})
    -- plot[domain=2.30:-2.30,samples=200] (\x,{-finalheight(\x)}) -- cycle;
  \draw[glued] plot[domain=-2.30:2.30,samples=200] (\x,{finalheight(\x)});
  \draw[glued] plot[domain=-2.30:2.30,samples=200] (\x,{-finalheight(\x)});
  \draw[axis] (-2.48,0)--(2.48,0);
  \node[font=\scriptsize,anchor=west,gray!75!black] at (2.48,.04) {$B$};
  \draw[tubeedge!75,densely dashed,thin]
     plot[domain=1.92:2.23,samples=36] (\x,{tubeheight(\x)});
  \draw[capedge!80,densely dashed,thin]
     plot[domain=1.82:2.19,samples=36] (\x,{capheight(\x)});
  \draw[gray!70,thin] (2.034,.336) circle (.14);
  \draw[gray!70,thin] (2.04,.49)--(1.38,.69);
  \node[font=\scriptsize,anchor=east] at (1.37,.69) {smoothing};
  \draw[gray!75,thin] (-1.02,-.66)--(-1.02,-.72)--(1.02,-.72)--(1.02,-.66);
  \node[font=\scriptsize,below] at (0,-.73) {$G$: unchanged};
  \node[font=\scriptsize,gray!75!black] at (0,-1.41)
    {$\Omega_\epsilon\subset T_\epsilon\cap C$};
\end{scope}

\node[font=\scriptsize,gray!65!black,align=center]
   at (5.55,-1.89)
   {Schematic longitudinal section along $B$ (not to scale).};
\end{tikzpicture}
\caption{Schematic construction of convex thin domains by capping and smoothing.}
\label{fig:convex-thin-tube}
\end{figure}
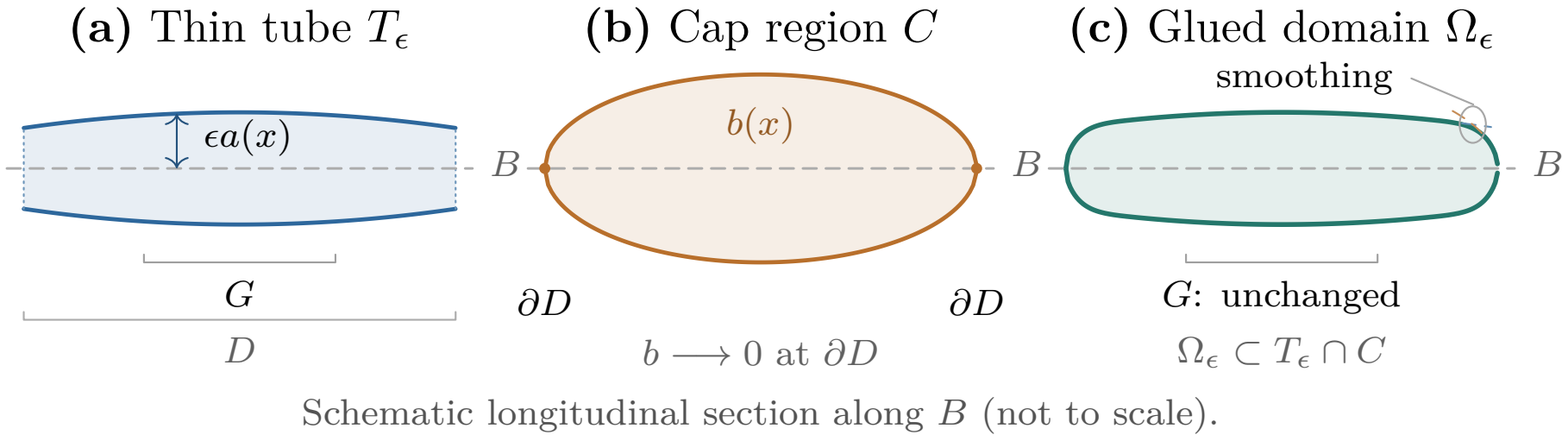

\subsection{Non-Convexity of Agmon Distance}
\label{Non-Convexity of Agmon Distance}

Our goal in this subsection is to construct a height function
satisfying the concavity condition
\eqref{concavity condition for height function}
whose associated Agmon distance is not geodesically convex.
We begin with the radial cosine function
$a_0(x)=\cos(\sqrt{\kappa}\,d_B(o,x))$,
which satisfies
$\operatorname{Hess}_B a_0=-\kappa a_0 g_B$.
In Fermi coordinates $(s,t)$ around a unit-speed
geodesic $\gamma$ starting at $o$, the spherical
cosine formula gives
\(
    a_0(s,t)=\cos(\sqrt{\kappa}s)
    \cos(\sqrt{\kappa}|t|).
\)

However, the first Dirichlet eigenfunction on a convex domain
of the round sphere is known to be log-concave
\cite{MR909159,MR3960269,MR4349140}.
Therefore, to produce a counterexample, we need to exploit the curvature
anisotropy by introducing different axial and transverse
frequencies. More precisely, we consider a geodesic $\gamma(s)$ in $B$ starting from $o=\gamma(0)$ and its Fermi coordinate 
\begin{equation}\label{definition of axial Fermi coordinates}
    (s,t)\mapsto \operatorname{exp}^{\perp}_{\gamma(s)}(P_{s}(t))
\end{equation}
where $P_{s}$ is the parallel transport of normal fiber of $\gamma$ in $B$ along $\gamma$.
We define the height function 
\begin{equation}\label{definition of height function}
    a(s,t):=\cos (\alpha s)\cos (\beta |t|),
\end{equation}
for parameters $\alpha,\beta$ satisfying $\sqrt{\rho}<\beta<\sqrt{\kappa}<\alpha$, where a closely related expression has appeared in the study of anisotropic oscillators on spheres~\cite{MR3548913}.

Notice that $\cos(\beta|t|)$ can be written as a smooth function of $r^2$ for $r:=|t|$ according to its Taylor expansion. Therefore, $a(s,t)$ is a smooth function defined near $(0,0)$. Moreover, by considering the reflection symmetry on $B$ along $\gamma$, we can show that $\operatorname{Hess}_{B}a$ has zero mixed-term. Hence, by direct differentiation along geodesic, we have 
\begin{equation}\label{lem:height-hessian}
        \operatorname{Hess}_B a
    =-a\begin{pmatrix}
        \alpha^2 & 0\\
        0 & \beta^2 I_{k-1}
    \end{pmatrix}
\end{equation}
with respect to the orthonormal Fermi frame along $\gamma$, and $a$ satisfies the concavity condition~\eqref{concavity condition for height function} according to~\eqref{Jacobi operator condition}. To apply Proposition~\ref{prop:convex-thin-tubes},
we use the following standard local convexity property
of gnomonic ellipsoids; see also
\cite[Appendix A.1]{khan2023modulusconcavityfundamentalgap}.

\begin{lemma}\label{Convexity of Fermi ellipsoids}
Let $B^k\subset (M^m,g)$ be an embedded totally
geodesic submanifold of constant sectional
curvature $\kappa>0$.
Suppose there exists a unit-speed geodesic
$\gamma:[-R,R]\to B$ contained in a strongly
convex neighborhood in $B$, where
$0<R<\pi/(2\sqrt{\kappa})$, such that
$d_M(\gamma(-R),\gamma(R))=2R$.
Then there exists $T_0>0$ such that, for every
$0<T<T_0$, the gnomonic ellipsoid
$D_{R,T}:=\{q_{R,T}<1\}$, where
\begin{equation}\label{definition of gnomonic ellipsoid}
    q_{R,T}(s,t):=
    \frac{\tan^2(\sqrt{\kappa}s)}
    {\tan^2(\sqrt{\kappa}R)}
    +\frac{\tan^2(\sqrt{\kappa}|t|)}
    {\tan^2(\sqrt{\kappa}T)\cos^2(\sqrt{\kappa}s)}
\end{equation}
in the Fermi coordinates
\eqref{definition of axial Fermi coordinates},
is a smooth strongly geodesically convex domain
with strictly convex boundary and
$\operatorname{diam}_B(D_{R,T})
=\operatorname{diam}_M(D_{R,T})=2R$.

\begin{proof}
Consider the gnomonic coordinates
$y_1=\tan(\sqrt{\kappa}s)$ and
$y'=\tan(\sqrt{\kappa}r)\omega/
\cos(\sqrt{\kappa}s)$, where $r=|t|$
and $\omega=t/|t|$.
Since $B$ has constant sectional curvature
$\kappa$, geodesics correspond to straight
lines in these coordinates.
Moreover, $D_{R,T}$ becomes the Euclidean
ellipsoid $\{Q<1\}$, where
$Q(y)=y_1^2/A^2+|y'|^2/H^2$,
$A=\tan(\sqrt{\kappa}R)$ and
$H=\tan(\sqrt{\kappa}T)$.
Since $D_{R,T}$ lies in a strongly convex
neighborhood for sufficiently small $T$,
it is strongly geodesically convex.

To verify the strict convexity of its boundary,
let $\eta$ be a geodesic tangent to
$\partial D_{R,T}$ and let $y(t)$ denote
its gnomonic coordinates.
Then $\ddot y(0)$ is parallel to $\dot y(0)$
and $dQ(\dot y(0))=0$.
Writing $q=q_{R,T}$ for simplicity, we have
$q=Q\circ y$. Consequently,
\[
\operatorname{Hess}_B q(\dot\eta,\dot\eta)
=D^2Q(\dot y,\dot y)>0
\]
at the tangency point, and hence
$\mathrm{II}_{\partial D_{R,T}}>0$.

By the radial distance formula $\ell(x)=\frac{1}{\sqrt{\kappa}}\arctan|y(x)|$, if $T<R$, then $\operatorname{diam}_{M}(D_{R,T})\leq 2R$, and hence 
\[
    2R=\operatorname{diam}_{M}(\gamma([-R,R]))
\leq \operatorname{diam}_{M}(\overline{D_{R,T}})
=\operatorname{diam}_{M}(D_{R,T})\leq \operatorname{diam}_{B}(D_{R,T})\leq 2R. 
\]
\end{proof}
\end{lemma}

We now aim to construct a short geodesic segment along which
the Agmon distance from $o$, as defined in
\eqref{definition of Agmon distance}, fails to be convex.
Recall that the Agmon distance is defined as the infimum of
$\sqrt{V}$-weighted lengths over all connecting curves,
where $V=\frac{\Lambda_{m-k}}{a(x)^2}-\frac{\Lambda_{m-k}}{a(o)^2}$. Its explicit computation is generally difficult.
In our setting, however, the calibration technique of
Harvey and Lawson~\cite{MR666108}
allows us to prove that $\gamma$ minimizes the weighted length
from $o$ to each of its points, see also \cite{MR3601088} for the application to weighted length.
\begin{lemma}\label{lem:axial-minimizing}
Let $a$ be the height function defined in
\eqref{definition of height function}, with
$\sqrt{\rho}<\beta<\sqrt{\kappa}<\alpha$,
and let $V$ be the corresponding effective potential
defined in~\eqref{definition of potential V}.
Fix $0<l<R<\pi/(2\alpha)$.
Then, for every sufficiently small $T>0$ 
the axial segment $\gamma|_{[0,s]}$
is a $\sqrt{V}$-weighted length minimizing curve from $o$ to $\gamma(s)$ in $D_{R,T}$ for every $0\leq s\leq l$.

\begin{proof}
We prove axial minimality by constructing
a calibration function. For convenience, write $\Lambda:=\Lambda_{m-k}$.
Since
$V(s,r)
=\Lambda\left(\sec^2(\alpha s)\sec^2(\beta r)-1\right)
=\Lambda\left(\tan^2(\alpha s)
+\sec^2(\alpha s)\tan^2(\beta r)\right)$,
the weighted length along $\gamma$ is
\[
F(s)=\sqrt{\Lambda}\int_0^s
\tan(\alpha t)\,dt
=\frac{\sqrt{\Lambda}}{\alpha}
\log\sec(\alpha s),
\]
where the same formula for $F$ extends to $-R<s<0$.
We consider the calibration function
$\Phi(s,r)=F(s)\cos^2(\sqrt{\kappa}r)$.

For $0\leq t<\pi/2$, we have
\(
\frac{d}{dt}\left(\tan t-2\log\sec t\right)
=(\tan t-1)^2\geq 0.
\)
Hence $2\log\sec(\alpha s)\leq|\tan(\alpha s)|$
for $|s|<R$, and consequently
\[
4\kappa F(s)^2
\leq \frac{\kappa}{\alpha^2}F'(s)^2
\leq F'(s)^2.
\]
In Fermi coordinates, we have
$|\nabla s|^2=\sec^2(\sqrt{\kappa}r)$,
$|\nabla r|^2=1$, and
$\langle\nabla s,\nabla r\rangle=0$.
Therefore,
\[
\begin{aligned}
|\nabla\Phi|^2
&=F'(s)^2\cos^2(\sqrt{\kappa}r)
+4\kappa F(s)^2\sin^2(\sqrt{\kappa}r)
\cos^2(\sqrt{\kappa}r)\\
&\leq F'(s)^2\left(
\cos^2(\sqrt{\kappa}r)
+\sin^2(\sqrt{\kappa}r)\cos^2(\sqrt{\kappa}r)
\right)\\
&\leq F'(s)^2
=\Lambda\tan^2(\alpha s)
\leq V.
\end{aligned}
\]
since \(
\cos^2\theta+\sin^2\theta\cos^2\theta=1-\sin^4\theta\leq1.
\)

For any absolutely continuous curve $\eta$
from $o$ to $\gamma(s)$ in $D_{R,T}$,
\[
L_V(\eta)\geq\int_\eta d\Phi
=F(s)-F(0)
=L_V(\gamma|_{[0,s]}),
\]
and $\gamma|_{[0,s]}$ minimizes the weighted length in $D_{R,T}$.
\end{proof}
\end{lemma}

We next construct shorter $\sqrt{V}$-weighted curves
from $o$ to points on normal geodesics through $\gamma(l)$.
By reflection symmetry, the first variation of the
weighted length vanishes. Thus, it suffices to find
a variation with negative second variation.

\begin{lemma}
\label{lem:transverse-competitors}
Fix $0<R<\pi/(2\sqrt{\kappa})$ and
$\sqrt{\rho}<\beta<\sqrt{\kappa}$.
Then there exist $\sqrt{\kappa}<\alpha<\pi/(2R)$
and $0<l<R$ such that
for every neighborhood $D$ of $\gamma([0,l])$
in the Fermi coordinate neighborhood and
every sufficiently small nonzero vector $t$ in transverse direction,
there exists a curve $\zeta_t\subset D$
joining $o$ to $(l,t)$ satisfying
\[
    L_V(\zeta_t)<L_V(\gamma|_{[0,l]}).
\]

\begin{proof}
Choose a parallel unit normal field $N$ along $\gamma$
and consider the variation
$\zeta_\epsilon(s)
=\exp_{\gamma(s)}(\epsilon h(s)N(s))$,
where $h$ is smooth and vanishes near $0$.
By reflection symmetry, the first variation of
weighted length vanishes.
Since
$V(s,r)=\Lambda_{m-k}
(\sec^2(\alpha s)\sec^2(\beta r)-1)$,
the first variation of $\sqrt{V}$ vanishes,
and direct differentiation gives
\(
\left.\frac{d^2}{d\epsilon^2}
\sqrt{V(\zeta_\epsilon)}\right|_{\epsilon=0}
=w(s)\frac{\beta^2}{\sin^2(\alpha s)}h^2.
\)
Combining it with the second variational formula
for the length functional, we have
\[
\left.\frac{d^2}{d\epsilon^2}
L_V(\zeta_\epsilon)\right|_{\epsilon=0}
=\int_0^l w(s)\left[
(h')^2+
\left(\frac{\beta^2}{\sin^2(\alpha s)}-\kappa\right)h^2
\right]\,ds,
\]
where $w(s)=\sqrt{\Lambda_{m-k}}\tan(\alpha s)$.

We show that this second variation is negative
for a suitable choice of $\alpha$, $h$, and $l$.
Set $\alpha_*=\pi/(2R)$.
Since $\beta^2<\kappa$, choose
$0<s_0<s_1<R$ and $c>0$ such that
$\beta^2/\sin^2(\alpha s)-\kappa\leq-c$
for $s\in[s_1,R]$ whenever
$\alpha<\alpha_*$ is sufficiently close to
$\alpha_*$.
Take $h=0$ on $[0,s_0]$ and
$h=1$ on $[s_1,R]$.
Then
\[
\begin{aligned}
\int_0^R w(s)\left[
(h')^2+
\left(\frac{\beta^2}{\sin^2(\alpha s)}
-\kappa\right)h^2
\right]\,ds
&\leq C-c\int_{s_1}^R w(s)\,ds\\
&=C-\frac{c\sqrt{\Lambda_{m-k}}}{\alpha}
\log\frac{\cos(\alpha s_1)}{\cos(\alpha R)}
\longrightarrow-\infty
\end{aligned}
\]
as $\alpha\uparrow\alpha_*$.
Fix such an $\alpha$ with negative integral
and choose $l<R$ sufficiently close to $R$
so that the second variation remains negative.

Since the first variation vanishes,
$L_V(\zeta_\epsilon)<L_V(\gamma|_{[0,l]})$
for all sufficiently small nonzero $\epsilon$.
As $h(0)=0$ and $h(l)=1$,
these curves join $o$ to
$\exp_{\gamma(l)}(\epsilon N(l))$.
The inequality holds uniformly in $N$ by
smoothness and compactness of the unit normal sphere,
and $\zeta_\epsilon\to\gamma|_{[0,l]}$ uniformly.
Hence the desired competitors lie in any prescribed
neighborhood $D$ for sufficiently small $|t|$.
\end{proof}
\end{lemma}

We next show that the Agmon distance is preserved
when the gnomonic ellipsoid is slightly shrunk
(cf. the notion of $V$-convexity in
Andrews--Hauer--Slegers~\cite[Definition~1.1]{MR5037978}).

\begin{lemma}[Distance-preserving subdomains]
\label{lem:distance-corridor}
Let $D=D_{R,T}\Subset B$ be a gnomonic ellipsoid with strictly convex boundary,
where $\alpha R<\pi/2$ and $\beta T<\pi/2$.
Then, for every $\tau\in(0,1)$ sufficiently
close to $1$, the domain $G:=\{q<\tau^2\}$
satisfies
\[
    d_V^G(x,y)=d_V^D(x,y)
    \qquad\text{for all }x,y\in G.
\]

\begin{proof}
Recall that $D_{R,T}=\{q<1\}$, where $q$
is the gnomonic ellipsoid defining function.
Since $a(s,r)=\cos(\alpha s)\cos(\beta r)$,
we have $s\partial_s a\leq0$ and
$r\partial_r a\leq0$.
On the other hand, $s\partial_s q\geq0$
and $r\partial_r q\geq0$, with strict
inequality in at least one direction away
from $o$.
By the orthogonality of Fermi coordinates,
\(
\nabla a
=(\partial_r a)\partial_r
+\frac{\partial_s a}{\cos^2(\sqrt\kappa r)}
\partial_s,
\)
and hence $\langle\nabla a,\nabla q\rangle<0$
on $\partial D$. Since
$V=\Lambda_{m-k}(a^{-2}-1)$, it follows
that $\partial_\nu V>0$ on $\partial D$,
where $\nu$ is the outward unit normal.

For $\tau<1$ sufficiently close to $1$,
$\partial G$ remains strictly convex, and
$D\setminus G$ lies in an outward normal
collar of $\partial G$ where
$\partial_\nu V>0$.
Writing $g_B=du^2+h_u$ in this collar,
strict convexity gives $h_u\geq h_0$,
while $\partial_\nu V>0$ gives
$V(z,u)\geq V(z,0)$.
Consequently, the normal projection
$P(z,u)=(z,0)$ does not increase weighted
length.

Extend $P$ by the identity on $\overline G$.
Every curve in $D$ joining $x,y\in G$
can then be projected into $\overline G$
without increasing its weighted length.
Approximating the projected curve by curves
in $G$ and taking infima yields
$d_V^G(x,y)\leq d_V^D(x,y)$.
The reverse inequality follows from
$G\subset D$.
\end{proof}
\end{lemma}

We now combine the preceding lemmas to complete the construction.
The resulting Agmon distance is nonconvex along a geodesic,
even though the domain is arbitrarily small and strictly convex,
and the height function satisfies the required curvature condition.
Moreover, the distance-preserving corridor allows us to retain
this nonconvexity when restricting to a smaller domain. To establish the nonconvexity of a connected
component of a superlevel set of the eigenfunction,
we also construct a path connecting the two
endpoints of the short geodesic segment.

\begin{proposition}[Nonconvexity of the Agmon distance]
\label{prop:nonconvex-agmon}
Let $B^k\subset(M^m,g)$ be an embedded totally
geodesic submanifold of constant sectional
curvature $\kappa>0$, satisfying the curvature
anisotropy condition~\eqref{Jacobi operator condition}.
Suppose there exists a unit-speed geodesic
$\gamma:[-R,R]\to B$, contained in a strongly
convex neighborhood in $B$, such that
$0<R<\pi/(2\sqrt{\kappa})$ and
$d_M(\gamma(-R),\gamma(R))=2R$.

Then there exist parameters
$\max\{\rho,0\}<\beta^2<\kappa<\alpha^2$
with $\alpha R<\pi/2$, a height function
$a(s,r)=\cos(\alpha s)\cos(\beta r)$, and
nested relatively compact domains
$o\in G\Subset D=D_{R,T}\Subset B$ with
\[
    \operatorname{diam}_B(D)
    =\operatorname{diam}_M(D)=2R,
\]
such that
\begin{enumerate}
    \item[(i)] $D$ is strongly geodesically
    convex with strictly convex boundary, and
    $-\operatorname{Hess}_B a-\rho a g_B>0$
    on $\overline D$;

    \item[(ii)] $a$ is positive on $\overline D$
    and attains a unique maximum $a(o)=1$ at $o$;

    \item[(iii)] the Agmon distance
    $S(x):=d_V^D(o,x)$ satisfies
    $S(x)=d_V^G(o,x)$ for every $x\in G$;

    \item[(iv)] there exists a geodesic
    $\sigma:[0,1]\to G$ such that
    $S(\sigma(0))=S(\sigma(1))<S(\sigma(1/2))$
    and a curve $\Gamma\subset G$ connecting
    $\sigma(0)$ and $\sigma(1)$ such that
    $\max_\Gamma S<S(\sigma(1/2))$.
\end{enumerate}

\begin{figure}[H]
\centering
\begin{tikzpicture}[x=1cm,y=1cm,line cap=round,line join=round]
    \definecolor{axisblue}{RGB}{18,117,203}
    \definecolor{outerpurple}{RGB}{117,39,135}
    \definecolor{innerred}{RGB}{189,38,55}
    \definecolor{pathgreen}{RGB}{102,148,51}
    \definecolor{segmentorange}{RGB}{190,107,26}

    \coordinate (o) at (0,0);

    \filldraw[fill=outerpurple!9,draw=outerpurple,line width=1.25pt]
        (o) ellipse [x radius=5.15,y radius=1.77];
    \filldraw[fill=innerred!8,draw=innerred,line width=1.3pt]
        (o) ellipse [x radius=4.25,y radius=1.29];

    \draw[axisblue,line width=1.45pt] (-7.25,0) -- (6.72,0);
    \node[axisblue,font=\Large] at (-6.55,0.55) {$\gamma$};
    \draw[axisblue,line width=1.1pt,fill=white]
        (6.72,0) circle[radius=0.095];
    \node[axisblue,anchor=north,font=\large]
        at (6.72,-0.25) {$\dfrac{\pi}{2\alpha}$};

    \coordinate (xhalf) at (3.50,0);
    \coordinate (xtop) at (3.50,0.43);
    \coordinate (xbot) at (3.50,-0.43);

    \draw[pathgreen,line width=1.45pt]
        (o) .. controls (1.05,0.40) and (2.45,0.64) .. (xtop);
    \draw[pathgreen,line width=1.45pt]
        (o) .. controls (1.05,-0.40) and (2.45,-0.64) .. (xbot);
    \node[pathgreen,font=\large] at (2.30,0.89) {$\Gamma$};

    \draw[segmentorange,line width=1.4pt] (xtop) -- (xbot);
    \node[segmentorange,font=\large,anchor=west]
        at (3.83,-0.20) {$\sigma$};

    \draw[segmentorange,line width=1pt,fill=white]
        (xtop) circle[radius=0.066];
    \draw[segmentorange,line width=1pt,fill=white]
        (xbot) circle[radius=0.066];
    \filldraw[segmentorange] (xhalf) circle[radius=0.056];

    \node[anchor=west,font=\small] at (3.69,0.57) {$x_0$};
    \node[anchor=west,font=\small] at (3.71,0.13) {$x_{1/2}$};
    \node[anchor=west,font=\small] at (3.69,-0.52) {$x_1$};

    \fill[axisblue] (o) circle[radius=0.064];
    \node[axisblue,font=\large,anchor=north]
        at (0,-0.32) {$o$};

    \node[outerpurple,font=\Large] at (4.95,2.07) {$D$};
    \node[innerred,font=\Large] at (-4.05,-1.60) {$G$};
\end{tikzpicture}
\caption{The axial geodesic $\gamma$ with $o=\gamma(0)$;
the convex domain $D$ and the distance-preserving corridor
$G\Subset D$; the transverse geodesic $\sigma$ with midpoint
$x_{1/2}=\gamma(l)$; and the comparison curve $\Gamma$
joining $x_0$ and $x_1$ through $o$.}
\label{fig:agmon-construction}
\end{figure}
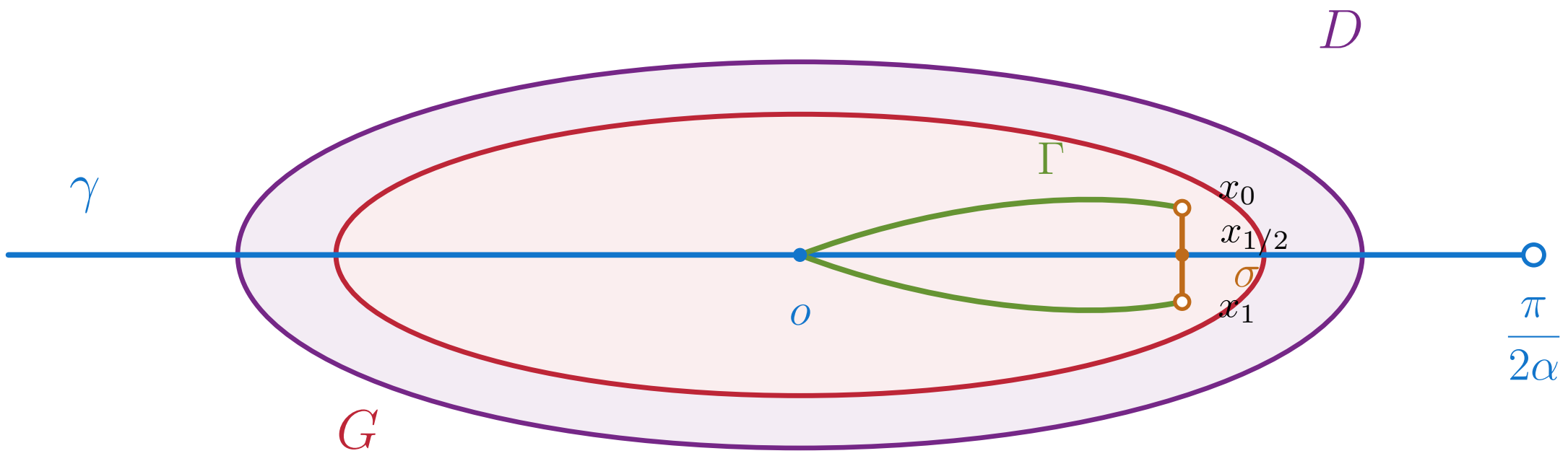

\begin{proof}
First, fix $\sqrt{\rho}<\beta<\sqrt{\kappa}$.
By Lemma~\ref{lem:transverse-competitors},
we may choose $\sqrt{\kappa}<\alpha<\pi/(2R)$
and $0<l<R$ such that the required negative
second variation holds.
 By \eqref{lem:height-hessian}, along $\gamma$ we have
    \[
    K:=-\operatorname{Hess}_Ba-\rho ag_B=a\begin{pmatrix}
        \alpha^2-\rho & 0\\
        0 & (\beta^2-\rho)I_{k-1}
    \end{pmatrix}.
    \]
    Hence $K$ is positive definite along $\gamma((-\frac{\pi}{2\alpha},\frac{\pi}{2\alpha}))$. Let $0<l<\frac{\pi}{2\alpha}$ be given by Lemma~\ref{lem:transverse-competitors}, and set $x_{1/2}:=\gamma(l)$. 
By Lemma~\ref{Convexity of Fermi ellipsoids},
for sufficiently small $T>0$, the gnomonic
Fermi ellipsoid $D=D_{R,T}$ is strongly
geodesically convex with strictly convex
boundary and
$\operatorname{diam}_B(D)
=\operatorname{diam}_M(D)=2R$. Since $K$ is positive definite along this compact segment, continuity allows us to choose the transverse radius sufficiently small so that $K>0$ and $a>0$ on $\overline D$. Moreover, since $a$ has a strict maximum at $o$ and no other point on the axial segment attains this value, we may further arrange that $a$ attains its unique maximum $a(o)=1$ on $\overline D$. By Lemma~\ref{lem:axial-minimizing}, the axial segment $\gamma([0,l])$ is the $\sqrt V$-weighted length minimizer from $o$ to $x_{1/2}$. By Lemma~\ref{lem:distance-corridor}, we may choose $G=\{q<\tau^2\}$ for $\tau<1$ sufficiently close to $1$, so that $d_V^G=d_V^D$ on $G$.

    Finally, choose a sufficiently short geodesic $\sigma$ normal to $\gamma$ at $x_{1/2}$, with $\sigma(1/2)=x_{1/2}$. By Lemma~\ref{lem:transverse-competitors}, Lemma~\ref{lem:axial-minimizing}, and the reflection symmetry of $D$ and $V$, the Agmon distance $S$ satisfies $S(\sigma(0))=S(\sigma(1))<S(\sigma(1/2))$. Let \(\Gamma\) be the curve obtained by joining the two comparison curves connecting \(o\) to \(\sigma(0)\) and \(\sigma(1)\), respectively. Since the weighted length of each comparison curve is strictly less than $S(x_{1/2})$, we obtain $\max_\Gamma S<S(\sigma(1/2))$, which completes the proof.
    
\end{proof}
\end{proposition}

\subsection{Failure of Quasi-Concavity with curvature anisotropy}
\label{subsec:applications}
We now combine the preceding construction with the Agmon
asymptotics to establish the failure of log-concavity.
The key observation is that the nonconvexity of the Agmon
distance persists for sufficiently thin tubes, yielding
a nonconvex superlevel set of the first Dirichlet eigenfunction.

\begin{theorem}\label{Failure of Log-Concavity with curvature anisotropy}
Let $(M^n,g)$ be a smooth Riemannian manifold,
$B^k\subset M$ an embedded totally geodesic
submanifold of constant sectional curvature
$K_{g|_B}\equiv\kappa>0$ for some $2\leq k<n$.
Assume there exists $0<\rho<\kappa$ such that
\[
    \langle R(X,\nu)\nu,X\rangle\leq\rho
\]
for every $p\in B$ and unit vectors
$X\in T_pB$, $\nu\in N_pB$.
Suppose there exists a unit-speed geodesic
$\gamma:[-d/2,d/2]\to B$ contained in a
strongly convex neighborhood in $B$, where
$0<d<\pi/\sqrt{\kappa}$, such that
$d_M(\gamma(-d/2),\gamma(d/2))=d$.

Then there exists a smooth relatively compact
domain $\Omega\Subset M$ with strictly convex
boundary and $\operatorname{diam}_M(\Omega)=d$
such that the first Dirichlet eigenfunction
$u$ has a regular superlevel set with a
non-geodesically-convex connected component,
and hence $u$ is not log-concave.

\begin{proof}
Let $o\in G\Subset D\Subset B$ be the nested
relatively compact domains in
Proposition~\ref{prop:nonconvex-agmon},
with $R=d/2$ and the corresponding parameters
$\alpha,\beta$.
Let $\epsilon_i\to0$ and
$\Omega_i:=\Omega_{\epsilon_i}$ be the convex
thin-tube domains obtained in
Proposition~\ref{prop:convex-thin-tubes}.
In particular,
$\operatorname{diam}_M(\Omega_i)=d$ and
$\mathrm{II}_{\partial\Omega_i}>0$.

Let $u_i$ be the positive $L^2$-normalized first
Dirichlet eigenfunction on $\Omega_i$, and set
$S_i:=-\epsilon_i\log(u_i|_G)$.
According to
Proposition~\ref{prop:nonconvex-agmon},
$\max_\Gamma S<S(\sigma(1/2))$.
By the uniform convergence in
Theorem~\ref{Agmon Asymptotics},
there exists a sufficiently large $i$
such that
$\max_\Gamma S_i<S_i(\sigma(1/2))$.
By Sard's theorem, there exists a regular
value
$u_i(\sigma(1/2))<c<\min_\Gamma u_i$.
Hence $\sigma(0)$ and $\sigma(1)$ lie in
the same connected component $C$ of the
superlevel set $\{u_i>c\}$, while
$\sigma(1/2)\notin C$.
Since $\sigma$ is a sufficiently short
ambient minimizing geodesic, $C$ is not
geodesically convex.
In particular, $u_i$ is not log-concave.
\end{proof}
\end{theorem}
We now derive two applications of the curvature-anisotropy
theorem. The first concerns locally symmetric spaces,
while the second provides counterexamples with arbitrarily
small curvature pinching and variation.

\begin{proof}[Proof of Theorem~\ref{counterexamples on locally symmetric space}]
By \cite[Theorem 5.1]{MR514561}, $M$ is locally
isometric to a symmetric space. Since the desired
statement for sufficiently small diameters is local,
we may work in a simply-connected symmetric space
of non-negative and non-constant sectional curvature.
By the de Rham decomposition theorem~\cite{MR152974},
\[
    M=\mathbb{R}^r\times N_1\times\cdots\times N_s,
\]
where each $N_i$ is a simply-connected, complete,
irreducible symmetric space. Since $M$ has non-negative
sectional curvature, each $N_i$ is compact by
\cite[Proposition 2.5.26]{MR3616138}.

If some $N_i$ is isometric to a round sphere,
we may take $B=N_i$, since the mixed sectional
curvatures between different factors vanish.
Otherwise, by Helgason's theorem
\cite[Theorem 4.1]{MR916480}, the symmetric-space
curvature identity
$R(\xi,X)X=-(\operatorname{ad}X)^2\xi$,
and \cite[Lemma 4.10, Proposition 4.11,
and the proof of Proposition 5.1]{MR916480},
there exists a proper totally geodesic round
submanifold $B$ in some $N_i$ of sectional
curvature $\kappa>0$ such that
\[
    \langle R(X,\nu)\nu,X\rangle
    \leq\frac{\kappa}{4}
\]
for every unit $X\in TB$ and $\nu\in NB$.
In either case, for every sufficiently small $d>0$,
we may choose a geodesic segment of length $d$
in $B$ contained in a strongly convex neighborhood
and minimizing in $M$. Thus the conclusion follows
from Theorem~\ref{Failure of Log-Concavity with curvature anisotropy}.

For $M=(\mathbb{CP}^N,g_{FS})$, $N\geq2$,
take a standard totally geodesic projective line
$B=\mathbb{CP}^1$, which has constant sectional
curvature $\kappa=4$.
Since $B$ is a complex submanifold, the
Fubini--Study curvature formula
$K(X,\nu)=1+3\langle JX,\nu\rangle^2$
gives $\rho=1$ for every unit
$X\in TB$ and $\nu\in NB$.
Moreover, $\operatorname{inj}(\mathbb{CP}^N)=\pi/2$,
so the required ambient-minimizing geodesic
exists for every $0<d<\pi/2$.
Finally, the standard $U(N-1)$-action fixing
$B$ pointwise preserves the normal fibers.
Hence the thin tubes, convex caps, and inward
smoothing can all be chosen $U(N-1)$-invariant,
which completes the proof.
\end{proof}

\begin{proof}[Proof of Theorem~\ref{Cinfty instability of log-concavity}]
Write the standard round metric on
$\mathbb S^n$ as
\[
    g_{\mathbb S^n}
    =dr^2+\cos^2r\,g_{\mathbb S^{n-1}},
    \qquad -\frac{\pi}{2}<r<\frac{\pi}{2}.
\]
Fix an even smooth function
$\chi:(-\pi/2,\pi/2)\to[0,1]$
such that $\chi=1$ near $r=0$ and
$\chi=0$ near $r=\pm\pi/2$.
For $0<\delta<1$, define
\[
    f_\delta(r)
    =(1-\delta\chi(r))\cos r,
    \qquad
    g_\delta=(1-\delta)^{-2}
    \left(dr^2+f_\delta(r)^2g_{\mathbb S^{n-1}}\right).
\]
Since $f_\delta=\cos r$ near the poles,
$g_\delta$ extends smoothly to
$\mathbb S^n$. Moreover, since $\chi$
is fixed, we have $g_\delta\to g_{\mathbb S^n}$
smoothly as $\delta\to0$.

We now verify the curvature-anisotropy
condition in Theorem~\ref{Failure of Log-Concavity with curvature anisotropy}.
First, since $\chi$ is even, $g_\delta$
is invariant under reflection
$(r,\theta)\mapsto(-r,\theta)$ along the equator
$B:=\{r=0\}$, and hence $B$ is a totally
geodesic submanifold of constant sectional
curvature $\kappa=1$.

On the other hand, since $\chi=1$ near $r=0$,
the warped-product curvature formula
\cite[p.99]{MR2243772}, together with
the constant rescaling, gives
\[
    \langle R(X,\nu)\nu,X\rangle
    =-(1-\delta)^2\frac{f_\delta''(0)}{f_\delta(0)}
    =(1-\delta)^2
\]
for every unit $X\in TB$ and $\nu\in NB$.
Consequently, $\rho=(1-\delta)^2<\kappa=1$.

Moreover, since $0\leq\chi\leq1$, we have
$g_\delta\geq g_{\mathbb S^n}$, with equality
on $TB$. Hence $d_{g_\delta}(x,y)=d_B(x,y)$
for every $x,y\in B$.
Since $B$ is isometric to the unit round
sphere, for every $0<d<\pi$ there exists
a unit-speed geodesic segment of length $d$
contained in a strongly convex neighborhood
in $B$ and minimizing in $(\mathbb S^n,g_\delta)$.

Since $\dim B=n-1\geq2$, the conclusion
follows from
Theorem~\ref{Failure of Log-Concavity with curvature anisotropy}.
\end{proof}

Finally, we combine the nonconvexity of the Agmon distance with the logarithmic transfer result to establish the corresponding counterexample for Schrödinger operators with convex potentials on the round sphere.
\begin{proof}[Proof of Theorem~\ref{counterexamples for Schrodinger operators}]
Fix $0<d<\pi$ and set $R=d/2$.
Consider the totally geodesic submanifold
$B=\mathbb S^n\times\{0\}$ in
$M=\mathbb S^n\times\mathbb R$.
By Proposition~\ref{prop:nonconvex-agmon},
we may choose a gnomonic ellipsoid
$\Omega=D_{R,T}\subset B$ with
$\operatorname{diam}(\Omega)=d$
and a positive height function
$a(s,r)=\cos(\alpha s)\cos(\beta r)$
such that $\operatorname{Hess}_B a<0$
on $\overline\Omega$ and the associated
Agmon distance $S$ is not geodesically convex.

Set $W=\Lambda_1(a^{-2}-1)$.
Since $\operatorname{Hess}_B a<0$, we have
\[
\operatorname{Hess}_B W
=6\Lambda_1a^{-4}da\otimes da
-2\Lambda_1a^{-3}\operatorname{Hess}_B a>0.
\]
By choosing slightly larger concentric
gnomonic ellipsoids
$\Omega\Subset G\Subset D$, the same
normal projection argument as in
Lemma~\ref{lem:distance-corridor}
ensures that the corresponding Agmon
distances agree on $\Omega$.
The thin-domain construction in
Proposition~\ref{prop:convex-thin-tubes}
therefore allows us to apply
Corollary~\ref{Schrodinger logarithmic transfer}.

Let $\psi_\epsilon$ be the positive first
Dirichlet eigenfunction of
$-\epsilon^2\Delta_B+W$ on $\Omega$,
normalized by $\max_\Omega\psi_\epsilon=1$.
Then $-\epsilon\log\psi_\epsilon\to S$
locally uniformly in $\Omega$.
By Proposition~\ref{prop:nonconvex-agmon},
for sufficiently small $\epsilon$,
there exists a regular value $c$ such that
the superlevel set $\{\psi_\epsilon>c\}$
has a non-geodesically-convex connected
component.

Finally, taking $V=\epsilon^{-2}W$,
we have $\operatorname{Hess}_B V>0$,
and $\psi_\epsilon$ is the first Dirichlet
eigenfunction of $-\Delta_B+V$ on $\Omega$.
This completes the proof.
\end{proof}

\begin{refcontext}[sorting=nyt]
    \printbibliography
\end{refcontext}
\end{document}